\documentclass{article}
\usepackage[margin=2cm]{geometry}
\usepackage{graphicx}
\usepackage{authblk}
\usepackage{amsmath,amsfonts,mathtools,amsthm}
\usepackage{algorithm,algpseudocode}
\usepackage{url}
\usepackage{color}
\usepackage{hyperref}
\usepackage[capitalise]{cleveref}
\numberwithin{figure}{section}
\numberwithin{table}{section}

\newcommand{\kappap}{\kappa_p}
\newcommand{\kappaj}{\bs{\kappa}_{\flux}}
\newcommand{\bs}[1]{\boldsymbol{#1}}
\newcommand{\flux}{\bs{\mathsf{j}}}
\newcommand{\scalarflux}{\mathsf{j}}
\newcommand{\diag}{\operatorname{diag}}

\newcommand{\GammaD}{\Gamma_{\mathrm{D}}}
\newcommand{\GammaN}{\Gamma_{\mathrm{N}}}
\newcommand{\gD}{g_{\mathrm{D}}}
\newcommand{\gN}{g_{\mathrm{N}}}
\newcommand{\gNh}{g_{\mathrm{N},h}}
\renewcommand{\div}{\operatorname{div}}
\newcommand{\Poly}{\mathbb{P}}
\newcommand{\RT}{\operatorname{RT}}
\newcommand{\Lagrange}{\operatorname{L}}
\newcommand{\NfreeJ}{N^{\mathrm{free}}_J}
\newcommand{\NfixJ}{N^{\mathrm{fix}}_J}
\newcommand{\NQ}{N_{\mathrm{Q}}}
\newcommand{\Nw}{N_{\mathrm{w}}}
\newcommand{\GD}{\bs{G}_{\mathrm{D}}}

\newcommand{\GhatD}{\widehat{\bs{G}}_{\mathrm{D}}}
\newcommand{\GN}{\bs{G}_{\mathrm{N}}}
\newcommand{\ud}{\mathrm{d}}
\newcommand{\ue}{\mathrm{e}}
\newcommand{\ui}{\mathrm{i}}
\newcommand{\Jfree}{\bs{J}^{\mathrm{free}}}
\newcommand{\Jhatfree}{\widehat{\bs{J}}{}^{\mathrm{free}}}
\newcommand{\Jfix}{\bs{J}^{\mathrm{fix}}}
\newcommand{\Jhatfix}{\widehat{\bs{J}}{}^{\mathrm{fix}}}
\newcommand{\Mfree}{\bs{M}^{\mathrm{free}}}
\newcommand{\Mfix}{\bs{M}^{\mathrm{fix}}}

\newcommand{\Bhat}{\widehat{\bs{B}}}
\newcommand{\Cfree}{\bs{C}^{\mathrm{free}}}
\newcommand{\Cfix}{\bs{C}^{\mathrm{fix}}}
\newcommand{\Atilde}{\widetilde{\bs{A}}}

\renewcommand{\Re}{\operatorname{Re}}
\renewcommand{\Im}{\operatorname{Im}}
\newcommand{\Kmid}{K_{\mathrm{mid}}}
\newcommand{\idx}{\operatorname{idx}}
\newcommand{\meas}{\operatorname{meas}}
\newcommand{\diam}{\operatorname{diam}}
\newtheorem{theorem}{Theorem}[section]
\newtheorem{lemma}[theorem]{Lemma}
\newtheorem{example}[theorem]{Example}
\title{Monte Carlo and Mixed Finite Element Schemes\\ for Heterogeneous Subdiffusion}
\author{Daniel Han}
\author{William McLean}
\affil{School of Mathematics and Statistics, 
The University of New South Wales}
\date{\today}

\begin{document}

\maketitle

\begin{abstract}
We describe two numerical methods for computing the density and flux of particles undergoing
spatially heterogeneous anomalous diffusion.  Numerical methods for the spatially 
homogeneous case can exploit the fact that the fractional time derivative commutes with 
the spatial derivatives, a property that breaks down if the fractional exponent is permitted 
to be a function of position.  

Our first method uses direct stochastic simulation of the underlying continuous-time random 
walk, and is computationally expensive even at low resolutions but provides an independent 
comparator for our second method. The latter works with the continuum description of anomalous 
diffusion in the form of a coupled pair of partial differential equations.  A mixed finite 
element method discretises this system in space to yield a large, sparse and stiff system of 
ordinary integro-differential equations that is reduced, via Laplace transformation, to a system of 
algebraic equations, some of whose coefficients are functions of the transform variable.  The 
density and flux are then recovered at selected times using a quadrature approximation to the 
Laplace inversion formula. Thus, for each quadrature point in the complex plane, a linear system 
must be solved to obtain the transforms of the density and flux.  

Several numerical examples in one and two dimensions demonstrate the effectiveness
of our mixed finite element scheme.  The flux is approximated using lowest-order Raviart--Thomas
elements, and the density with piecewise constants (that is, discontinuous $P_0$ elements).
Local conservation of mass holds and the scheme is robust to jumps in the fractional exponent 
and equation coefficients across element boundaries.  Such jumps generally cause the density to 
be discontinuous across the same interfaces, making the use of discontinuous elements advantageous.
\end{abstract}

\tableofcontents

\section{Introduction}

Spatial variation in trapping change both the rate of transport and the distribution of mass of random walks.
Examples of heterogeneous and anomalous transport can be found in cell biology \cite{wong2004anomalous,xu2011subdiffusion,fedotov2021variable}, porous media \cite{drazer1999experimental,briggs2013simultaneous,terenzi2019spatially} and amorphous semiconductors \cite{scher1975anomalous,schumm1989spatially}. 
Each of these scientific examples involves a randomly walking particle moving in environments that contain traps that are spatially heterogeneous.
In a continuous-time random walk (CTRW), a particle waiting at position $\bs{x}$ may have a heavy-tailed residence time with survival probability proportional to $t^{-\alpha(\bs{x})}$, where $0<\alpha(\bs{x})\leq1$ is a space-dependent fractional exponent.
This heavy tailed residence time has divergent mean and represents trapping of the particle at position $\bs{x}$.
We note that regions where $\alpha(\bs{x}) \geq 1$ correspond to regions of ordinary diffusion.
The resulting model in the continuum limit has a fractional order that varies in space \cite{chechkin2005fractional,straka2018variable,angstmann2025global}.

We study a density $p$ and flux $\flux$ governed by
\begin{equation}
    \frac{\partial p}{\partial t}+\nabla\cdot\flux=0 
    \qquad\text{and}\qquad 
    \kappaj(\bs{x})\,\flux+ \nabla\left[ \kappap(\bs{x})\partial_t^{1-\alpha(\bs{x})}p \right]=\bs{0}.
    \label{eq:flux definition}
\end{equation}
Here $\partial_t^{1-\alpha(\bs{x})}$ is the Riemann-Liouville time-fractional derivative
of order~$1-\alpha(\bs{x})$, the scalar~$\kappap$ controls the local rate of departure, 
and the positive-definite tensor~$\kappaj$ controls transport across space.
The random walk construction below gives a diagonal $\kappaj$ whose entries reflect the probabilities of crossing region boundaries (cell faces). 
With $\kappaj=\bs{I}$, \eqref{eq:flux definition} reduces to the space-dependent variable-order time-fractional diffusion equation.
Under a zero-flux boundary condition, the first equation in~\eqref{eq:flux definition} 
is a continuity equation that ensures conservation of total mass.  Classical
Fickian diffusion~$\flux=-\bs{D}\nabla p$ arises as the special case
$\alpha(\bs{x})\equiv1$, $\kappap(\bs{x})\equiv\text{const}$ and
$\bs{D}(\bs{x})=\kappap\kappaj(\bs{x})^{-1}$.

Formulated through an underlying CTRW, the position of the fractional derivative inside the spatial differential operator is an essential feature of the model. 
Usual solution methods involving Laplace transforms cannot be used as the fractional derivative now also is spatially dependent and does not commute with the spatial differential operator, in this case the Laplacian.
Consequently, the usual interchangability between the constant-order Riemann-Liouville and Caputo time-fractional derivatives cannot be used and the two variable-order equations do not describe equivalent models.
It has been shown that making the fractional exponent space dependent produces logarithmically-slow aggregation near the minimum values of $\alpha(\bs{x})$ \cite{fedotov2019asymptotic} with exact solutions also being available for specific forms of $\alpha(\bs{x})$ \cite{roth2020inhomogeneous}.
Furthermore, the density itself may be discontinuous at an interface, making accurate and mass conserving approximations of the flux important features of any numerical method.

Existing computational methods include lattice master equations \cite{angstmann2025global} and numerical inversion of Laplace-domain solutions \cite{roth2020inhomogeneous}.
Finite element methods have also been analysed for a related space-dependent variable-order equation with flows \cite{nie2026analysis}. The aim of this paper is to compute both the density and flux for \eqref{eq:flux definition} in the presence of heterogeneous coefficients and interfaces.
We also compare the numerical method with direct stochastic simulations, which provide an independent and faithful comparison to the underlying random walk described by~\eqref{eq:flux definition} on the same spatial mesh, albeit at a much greater computational cost.

\cref{sec: random walk} describes a cell-centred random walk with position dependent 
waiting times and face dependent transmission probabilities.
In the diffusion limit, this random walk identifies the coefficients 
in~\eqref{eq:flux definition}, and \cref{sec: stochastic simulations} describes an 
algorithm for sampling the random walk to obtain Monte Carlo estimates of 
the density and flux.
\cref{sec: mixed FEM} discretises the continuum 
problem \eqref{eq:flux definition} with Raviart--Thomas mixed finite elements.
This method satisfies a mass balance on each finite element and permits jump discontinuities
in the fractional exponent and transport coefficients across element boundaries.
In \cref{sec: time discretisation}, we then recover the solution at specific times by 
applying hyperbolic-contour quadrature to the Laplace inversion formula \cite{LopezFernandezPalencia2004,WeidemanTrefethen2007}.
This method avoids having to store the entire time-stepping history of the density, which often limits numerical methods when time-fractional derivatives are involved.

\cref{sec: numerical examples} demonstrates the effectiveness of the finite element method,
and its agreement with stochastic simulations, by presenting numerical examples in both one and two spatial dimensions.
We use exact solutions (with constant~$\alpha$) to benchmark accuracy for density and flux,
observing second-order spatial accuracy for the finite element method.
The examples also show the effects of trapping and transmission in heterogeneous environments due to discontinuous coefficients.
All examples exhibit mass aggregation near the minima of $\alpha(\bs{x})$, even against the direction of transport.

\section{Underlying random walk}\label{sec: random walk}

This section describes how the PDE model of heterogeneous subdiffusion arises from a random walk, 
setting the scene for our two numerical schemes.  
\subsection{Cell-centred lattice}
Let $\Omega=(0,L_1)\times\cdots\times(0,L_d)\subseteq\mathbb{R}^d$ denote a Cartesian 
product of intervals, and partition~$\Omega$ into non-overlapping cells
\[
C_{\bs{a}}=\bigl((a_1-1)h_1,a_1h_1\bigr)\times
\bigl((a_2-1)h_2,a_2h_2\bigr)\times\cdots\bigl((a_d-1)h_d,a_dh_d\bigr)
\]
for $\bs{a}=(a_1,a_2,\ldots,a_d)$, $a_i\in\{1,2,\ldots,N_i\}$~and 
$i\in\{1,2,\ldots,d\}$.  We define a cell-centred
lattice~$\mathfrak{L}$ consisting of the $N=N_1N_2\cdots N_d$ points
\[
\bs{x}_{\bs{a}}=\sum_{i=1}^d(a_i-\tfrac12)h_i\bs{e}_i
=\bigl((a_1-\tfrac12)h_1,(a_2-\tfrac12)h_2,\ldots,(a_d-\tfrac12)h_d\bigr),
\]
where $\bs{e}_i$ denotes the $i$th standard basis vector in~$\mathbb{R}^d$.  
(Thus, $\bs{x}_{\bs{a}}$ is the centroid of~$C_{\bs{a}}$.)  

In each interior cell~$C_{\bs{a}}$, the lattice point~$\bs{x}_{\bs{a}}$ has $2d$ 
nearest neighbour points, namely $\bs{x}_{\bs{a}\pm\bs{e}_i}$ 
for~$i\in\{1,2,\ldots,d\}$.  We form a  $(2d)$-tuple 
$\mathcal{N}(\bs{a})$ consisting of the index tuples of these nearest neighbours:
\[
\mathcal{N}(\bs{a})=\bigl(\bs{a}+\bs{e}_1, \bs{a}-\bs{e}_1, \bs{a}+\bs{e}_2,
\bs{a}-\bs{e}_2, \ldots,\bs{a}+\bs{e}_d, \bs{a}-\bs{e}_d\bigr).
\]
When $C_{\bs{a}}$ is a boundary cell, the definition  of~$\mathcal{N}(\bs{a})$ 
is modified by substituting $\bs{a}$ for~$\bs{a}-\bs{e}_i$ if $a_i=0$, and 
for~$\bs{a}+\bs{e}_i$ if $a_i=N_i$. Hence, $\bs{x}_{\bs{a}}$ then counts 
as a nearest neighbour of itself; see \cref{ex: idx} below.

The boundaries of the cells are composed of facets of the form
\[
F_{\bs{a},i}=\bigl((a_1-1)h_1,a_1h_1\bigr)\times\cdots
\times\{a_ih_i\}\times\cdots\times\cdots\bigl((a_d-1)h_d,a_dh_d\bigr).
\]
If the $(d-1)$-chain $\partial C_{\bs{a}}$ is oriented by its 
outward unit normal, and $F_{\bs{a},i}$ by the basis 
vector~$\bs{e}_i$, then
\[
\partial C_{\bs{a}}=\sum_{i=1}^d F_{\bs{a},i}
    -\sum_{i=1}^d F_{\bs{a}-\bs{e}_i,i}.
\]
The centroid of~$F_{\bs{a},i}$ is $\bs{x}_{\bs{a}}+\tfrac12h_i\bs{e}_i$.

\subsection{Waiting time distribution}
For each point~$\bs{x}\in\Omega$, let $\psi(\bs{x},t)$ be a
probability density function, that is, $\psi(\bs{x},t)\ge0$ 
for~$0\le t<\infty$ with $\int_0^\infty\psi(\bs{x},t)\,\ud t=1$.
Since we are interested in the subdiffusive case, $\psi(\bs{x},t)$ is assumed to
be a power law. More precisely, there are functions $\alpha(\bs{x})$ and $A(\bs{x})$,
with a constant~$\delta>0$, such that
\begin{equation}\label{eq: power law}
\bigl|t^{1+\alpha(\bs{x})}\psi(\bs{x},t)-A(\bs{x})\bigr|\le Ct^{-\delta}
\quad\text{for $\bs{x}\in\Omega$ and $1\le t<\infty$,}
\end{equation}
with $0<\alpha_{\min}\le\alpha(\bs{x})\le\alpha_{\max}<1$ for all
$\bs{x}\in\Omega$.  Thus,
$\psi(\bs{x},t)\sim A(\bs{x})t^{-1-\alpha(\bs{x})}$ as~$t\to\infty$.
The survival function,
\begin{equation}\label{eq: survival}
\Psi(\bs{x},t)=\int_t^\infty\psi(\bs{x},s)\,\ud s
=1-\int_0^t\psi(\bs{x},s)\,\ud s,
\end{equation}
gives the probability that a random walker waits at a lattice 
point~$\bs{x}=\bs{x}_{\bs{a}}$ for at least a time~$t$.  It follows 
from~\eqref{eq: power law} that
\[
\bigl|t^{\alpha(\bs{x})}\Psi(\bs{x},t)-A(\bs{x})/\alpha(\bs{x})\bigr|\le Ct^{-\delta}
\quad\text{for $\bs{x}\in\Omega$ and $1\le t<\infty$,}
\]
so $\Psi(\bs{x},t)\sim[A(\bs{x})/\alpha(\bs{x})]t^{-\alpha(\bs{x})}$ as~$t\to\infty$.

We will need the Laplace transform of~$\psi$, denoted by 
\[
\hat\psi(\bs{x},z)=\mathcal{L}_{t\to z}\{\psi(\bs{x},t)\}
    =\int_0^\infty \ue^{-zt}\psi(\bs{x},t)\,\ud t.
\]
Let $U(\bs{x},t)=\int_0^t\Psi(\bs{x},s)\,\ud s$ and observe that
\[
U(\bs{x},t)\sim\frac{A(\bs{x})S(\bs{x},t)}{\alpha(\bs{x})\bigl(1-\alpha(\bs{x})\bigr)}
\,t^{1-\alpha}\quad\text{as $t\to\infty$,}
\]
where $S(\bs{x},t)=1+O(t^{-\delta})$ is slowly varying in~$t$. By Karamata’s 
Tauberian theorem~\cite[Section~1.7]{BinghamEtAl1989}, 
\begin{equation}\label{eq: Psi hat B}
\widehat\Psi(\bs{x},z)=\int_0^\infty\ue^{-zt}dU(t)
\sim B(\bs{x})S(\bs{x},1/z)\,z^{\alpha(\bs{x})-1}
\quad\text{as $z\to0$,}\quad\text{where } 
B(\bs{x})=\frac{A(\bs{x})\Gamma\bigl(1-\alpha(\bs{x})\bigr)}{\alpha(\bs{x})},
\end{equation}
and since $z\widehat\Psi(\bs{x},z)=1-\hat\psi(\bs{x},z)$ it follows that
\begin{equation}\label{eq: hat psi behaviour}
\widehat\Psi(\bs{x},z)\sim B(\bs{x})z^{\alpha(\bs{x})-1}
\quad\text{and}\quad
\hat\psi(\bs{x},z)\sim 1-B(\bs{x})z^{\alpha(\bs{x})}
\quad\text{as $z\to0$.}
\end{equation}

\subsection{Conservation of mass}
With the above preliminaries established, consider a continuous time random 
walk (CTRW) in which a random walker arrives 
at a lattice point~$\bs{X}_t=\bs{x}_{\bs{a}}\in\mathfrak{L}$ at time~$t$, waits a 
random time~$T$ drawn from the probability distribution given 
by~$\psi(\bs{X}_t,\cdot)$, and then jumps to  one of the 
$2d$~nearest neighbours, that is, $\bs{X}_{t+T}=\bs{x}_{\bs{a}'}$ 
for some~$\bs{a}'\in\mathcal{N}(\bs{a})$. Each  of the $2d$ possible choices 
for~$\bs{a}'$ is assumed to be equally likely.
When $C_{\bs{a}}$ is a boundary cell,  the definition 
of~$\mathcal{N}(\bs{a})$ means that the 
choice~$\bs{X}_{t+T}=\bs{x}_{\bs{a}}$ occurs with probability $n/(2d)$, where
$n$ is the number of times that $\bs{a}$ occurs in the 
sequence~$\mathcal{N}(\bs{a})$.  Since the walker must always 
land on a lattice point in~$\Omega$, we are enforcing a zero-flux boundary 
condition on~$\partial\Omega$.

Let $P(\bs{a},t)$ denote the probability of finding a random  walker at 
the lattice point~$\bs{x}_{\bs{a}}\in\mathfrak{L}$ at  time~$t\in[0,\infty)$, 
and let $I^+(\bs{a},t)$~and $I^-(\bs{a},t)$  denote respectively the expected 
rates at  which a walker arrives at and departs  from~$\bs{x}_{\bs{a}}$. Since 
a walker arriving at a lattice point is equally likely to have come from each 
of that point's $2d$~nearest neighbours, 
\[
I^+(\bs{a},t)=\frac{1}{2d}\sum_{\bs{a}'\in\mathcal{N}(\bs{a})}I^-(\bs{a}',t),
\]
and conservation of probability requires that
\begin{equation}\label{eq: P I+ I-}
\frac{dP(\bs{a},t)}{dt}=I^+(\bs{a},t)-I^-(\bs{a},t)
        =\frac{1}{2d}\sum_{\bs{a}'\in\mathcal{N}(\bs{a})}\Bigl(
        I^-(\bs{a}',t)-I^-(\bs{a},t)\Bigr).
\end{equation}
For~$\bs{a}'\in\mathcal{N}(\bs{a})$, denote the probability flux 
from~$C_{\bs{a}}$ to~$C_{\bs{a}'}$ by
\begin{equation}\label{eq: J I-}
J(\bs{a},\bs{a}',t)=\frac{1}{2d}\Bigl(I^-(\bs{a},t)-I^-(\bs{a}',t)\Bigr),
\end{equation}
and so re-write \eqref{eq: P I+ I-} as
\begin{equation}\label{eq: P J conservation}
\frac{dP(\bs{a},t)}{dt}+\sum_{\bs{a}'\in\mathcal{N}(\bs{a})}J(\bs{a},\bs{a}',t)=0.
\end{equation}

For an ensemble of~$\Nw$ random  walkers, each with mass~$m>0$, define the 
lattice mass density~$p_{\mathfrak{L}}$ by
\[
p_{\mathfrak{L}}(\bs{x},t)=\frac{\Nw m}{\meas(C_{\bs{a}})}\,P(\bs{a},t)
\quad\text{for $\bs{x}\in C_{\bs{a}}$,}
\]
where $\meas(C_{\bs{a}})$ is the $d$-dimensional measure  of the cell~$C_{\bs{a}}$.
We also define a mass flux density vector~$\flux_{\mathfrak{L}}$ such that 
\[
\flux_{\mathfrak{L}}(\bs{x},t)\cdot\bs{e}_i
    =\frac{\Nw m}{\meas(F_{\bs{a},i})}J(\bs{a},\bs{a}+\bs{e}_i,t)
\quad\text{if $\bs{x}\in C_{\bs{a}}$ and $x_i=(\bs{x}_{\bs{a}})_i+\tfrac12h_i\bs{e}_i$,}
\]
and
\[
\flux_{\mathfrak{L}}(\bs{x},t)\cdot\bs{e}_i
    =\frac{\Nw m}{\meas(F_{\bs{a}-\bs{e}_i,i})}J(\bs{a}-\bs{e}_i,\bs{a},t)
\quad\text{if $\bs{x}\in C_{\bs{a}}$ and $x_i=(\bs{x}_{\bs{a}})_i-\tfrac12h_i\bs{e}_i$,}
\]
where $\meas(F_{\bs{a},i})$ is the $(d-1)$-dimensional measure of the 
facet~$F_{\bs{a},i}$.  We can assume, for instance, that within in each cell
the $i$th component of~$\flux_{\mathfrak{L}}(\bs{x},t)$ varies linearly 
with~$x_i$ and is independent of~$x_{i'}$ for~$i'\ne i$.

Suppose there exists a smooth time-dependent scalar field~$p$ and a smooth vector 
field~$\flux$ on~$\Omega$ such that $p_{\mathfrak{L}}\to p$~and 
$\flux_{\mathfrak{L}}\to\flux$ on~$\Omega\times[0,\infty)$ as the lattice
spacings~$h_i$ tend to zero.  Since $\meas(F_{\bs{a},i})=\meas(F_{\bs{a}-\bs{e}_i,i})
=\meas(C_{\bs{a}})/h_i$,
\begin{align*}
\sum_{\bs{a}'\in\mathcal{N}(\bs{a})}J(\bs{a},\bs{a}',t)
    &=\sum_{i=1}^d\bigl[J(\bs{a},\bs{a}+\bs{e}_i,t)-J(\bs{a}-\bs{e}_i,\bs{a},t)\bigr]\\
    &=\frac{\meas(C_{\bs{a}})}{\Nw m}\sum_{i=1}^d
    \frac{\flux_{\mathfrak{L}}(\bs{x}_{\bs{a}}+\tfrac12h_i\bs{e}_i,t)\cdot\bs{e}_i
    -\flux_{\mathfrak{L}}(\bs{x}_{\bs{a}}-\tfrac12h_i\bs{e}_i,t)\cdot\bs{e}_i}{h_i},
\end{align*}
so dividing both sides of~\eqref{eq: P J conservation} by~$\meas(C_{\bs{a}})/(\Nw m)$ 
and then sending $h_i\to0$ for all~$i$ yields the continuity equation,
\begin{equation}\label{eq: continuity eqn}
\frac{\partial p}{\partial t}+\nabla\cdot\flux=0
\quad\text{for $\bs{x}\in\Omega$ and $0\le t<\infty$.}
\end{equation}

\subsection{Diffusion limit}\label{sec: diffusion limit}

Under Laplace transformation, \eqref{eq: J I-} becomes
\begin{equation}\label{eq: J hat I-}
\widehat J(\bs{a},\bs{a}',z)
=\frac{1}{2d}\Bigl(\hat I^-(\bs{a},z)-\hat I^-(\bs{a}',z)\Bigr)
\end{equation}
The rates $I^+$~and $I^-$ are related via the waiting-time 
distribution~$\psi$ by~\cite[Eqn.~(4)]{chechkin2005fractional}
\[
I^-(\bs{a},t)=\psi(\bs{x}_{\bs{a}},t)P(\bs{a},0)
    +\int_0^t\psi(\bs{x}_{\bs{a}},t-s)I^+(\bs{a},s)\,\ud s,
\]
and it follows from this equation and \eqref{eq: P I+ I-} that
\[
\hat I^-(\bs{a},z)=\hat\psi(\bs{x}_{\bs{a}},z)P(\bs{a},0)+\hat\psi(\bs{x}_{\bs{a}},z)\hat I^+(\bs{a},z)
\quad\text{and}\quad
z\widehat P(\bs{a},z)-P(\bs{a},0)=\hat I^+(\bs{a},z)-\hat I^-(\bs{a},z).
\]
Eliminating $\hat I^+(\bs{a},z)$ and using $z\widehat\Psi(\bs{x},z)=1-\hat\psi(\bs{x},z)$, we find 
that~\cite[Eqn.~(6)]{chechkin2005fractional} 
\begin{equation}\label{eq: I- P Laplace}
\hat I^-(\bs{a},z)=\frac{\hat\psi(\bs{x}_{\bs{a}},z)}{\widehat\Psi(\bs{x}_{\bs{a}},z)}\,
\widehat P(\bs{a},z)=\frac{\meas(C_{\bs{a}})}{\Nw m}\,\Phi(\bs{x}_{\bs{a}},z)
\quad\text{where}\quad
\Phi(\bs{x},z)=\frac{\hat\psi(\bs{x},z)}{\widehat\Psi(\bs{x},z)}\,\hat p_{\mathfrak{L}}(\bs{x},z).
\end{equation}
Thus, after multiplying both sides of~\eqref{eq: J hat I-} 
by~$\Nw mh_i/\meas(C_{\bs{a}})=\Nw m/\meas(F_{\bs{a},i})$, we have
\begin{equation}\label{eq: j hat F}
\hat{\flux}_{\mathfrak{L}}(\bs{x}_{\bs{a}}+\tfrac12h_i\bs{e}_i,z)\cdot\bs{e}_i
+\frac{h_i}{2d}[\Phi(\bs{x}_{\bs{a}}+h_i\bs{e}_i,z)-\Phi(\bs{x}_{\bs{a}},z)]=0.
\end{equation}

To take the  diffusion limit, define a family of waiting time distributions 
depending on a  dimensionless parameter~$\tau>0$,
\begin{equation}\label{eq: psi tau}
\psi_\tau(\bs{x},t)=\frac{\psi\bigl(\bs{x},t/b_\tau(\bs{x})\bigr)}{b_\tau(\bs{x})}
\quad\text{where}\quad b_\tau(\bs{x})=\tau^{1/\alpha(\bs{x})}t_0(\bs{x}).
\end{equation}
Here, $t_0(\bs{x})$, and hence also $b_\tau(\bs{x})$, have the dimensions of 
time~\cite{angstmann2025global,straka2018variable}; both are assumed strictly
positive. Replacing $\psi$ with~$\psi_\tau$ leads to $\Psi_\tau$, $P_\tau$, 
$I^\pm_\tau$, $p_{\mathfrak{L},\tau}$, $\Phi_\tau$ etc.
corresponding to $P$, $\Psi$, $I^\pm$, $p_{\mathfrak{L}}$, $\Phi$ etc.
Recalling \eqref{eq: hat psi behaviour}, we see that
\[
\hat\psi_\tau(\bs{x},z)=\hat\psi\bigl(\bs{x},b_\tau(\bs{x})z\bigr)
\sim 1-B(\bs{x})[b_\tau(\bs{x})z]^{\alpha(\bs{x})}
\]
and
\[
z\widehat\Psi_\tau(\bs{x},z)=1-\hat\psi_\tau(\bs{x},z)
\sim B(\bs{x})[b_\tau(\bs{x})z]^{\alpha(\bs{x})}
\]
if $b_\tau(\bs{x})z\to0$.

We fix~$\theta_i>0$ and send $\tau\to0$~and $h_i\to0$ 
with~$h_i^2/\tau\to\theta_i$.  Since $b_\tau(\bs{x})\to0$, and
assuming $p_{\mathfrak{L},\tau}(\bs{x},t)$ converges appropriately to a 
scalar field~$p(\bs{x},t)$,
\[
\Phi_\tau(\bs{x},z)
\sim\frac{z^{1-\alpha(\bs{x})}}{B(\bs{x})b_\tau(\bs{x})^{\alpha(\bs{x})}}\,
\hat p_{\mathfrak{L},\tau}(\bs{x},z)
\]
and so
\[
\frac{h_i}{2d}[\Phi_\tau(\bs{x}+h_i\bs{e}_i,z)-\Phi_\tau(\bs{x},z)]
=\frac{h_i^2/\tau}{2d}\,\frac{\Phi_\tau(\bs{x}+h_i\bs{e}_i,z)
    -\Phi_\tau(\bs{x},z)}{h_i}
\to\frac{\theta_i}{2d}\,\frac{\partial}{\partial x_i}\biggl(
\frac{z^{1-\alpha(\bs{x})}\hat p(\bs{x},z)}{%
B(\bs{x})t_0(\bs{x})^{\alpha(\bs{x})}}\biggr),
\]
Therefore, assuming $\flux_{\mathfrak{L},\tau}(\bs{x},t)$ converges appropriately
to a vector  field~$\flux(\bs{x},t)$,
\begin{equation}\label{eq: j hat limit}
\hat\flux(\bs{x},z)\cdot\bs{e}_i+\theta_i\,\frac{\partial}{\partial x_i}\Bigl(
    \kappap(\bs{x})\,z^{1-\alpha(\bs{x})}\hat p(\bs{x},z)\Bigr)=0
\quad\text{where}\quad
\kappap(\bs{x})=\frac{1}{2dB(\bs{x})t_0(\bs{x})^{\alpha(\bs{x})}}.
\end{equation}
The Riemann--Liouville time-fractional derivative of~$p$,
\begin{equation}\label{eq:RLderivative}
\partial_t^{1-\alpha(\bs{x})}{p(\bs{x},t)}=\frac{\partial}{\partial t}\int_{0}^{t} 
    \frac{(t-s)^{\alpha(\bs{x})-1}}{\Gamma\left(\alpha(\bs{x})\right)}\,
    {p(\bs{x},s)}\,\ud s,
\end{equation}
has the Laplace transform
\[
\mathcal{L}_{t\to z}\bigl\{\partial_t^{1-\alpha(\bs{x})}p(\bs{x},t)\bigr\}
    =z^{1-\alpha(\bs{x})}\hat p(\bs{x},z),
\]
so \eqref{eq: j hat limit} implies that
\begin{equation}
\flux(\bs{x},t)\cdot\bs{e}_i+\theta_i\,\frac{\partial}{\partial x_i}\Bigl(
    \kappap(\bs{x})\,\partial_t^{1-\alpha(\bs{x})} p(\bs{x},t)\Bigr)=0
    \quad\text{for $\bs{x}\in\Omega$ and $0\le t<\infty$.}
\end{equation}
If $\theta_i=\theta$ for all~$i$, then alternatively this
common limit can be incorporated in the definition of~$\kappap$, that is,
\begin{equation}\label{eq: J p theta}
\flux+\nabla\bigl(\kappap(\bs{x})\partial_t^{1-\alpha(\bs{x})}
p(\bs{x},t)\bigr)=\bs{0}\quad
\text{where $\kappap(\bs{x})=\frac{\theta}{2dB(\bs{x})t_0(\bs{x})^{\alpha(\bs{x})}}$.}
\end{equation}

\subsection{A generalisation}

We can modify the CTRW by associating a transit 
probability~$Q_i=Q_i(\bs{x}_{\bs{a}}+\tfrac12h_i\bs{e}_i)$
with the facet~$F_{\bs{a},i}$: the interpretation is that a random 
walker jumping from~$\bs{x}_{\bs{a}}$ to~$\bs{x}_{\bs{a}+\bs{e}_i}$
either successfully passes through~$F_{\bs{a},i}$ with  probability~$Q_i$, 
or else fails and stays at~$\bs{x}_{\bs{a}}$ with probability~$1-Q_i$.
The same probabilities apply to a walker jumping in the opposite
direction from~$\bs{x}_{\bs{a}+\bs{e}_i}$ to~$\bs{x}_{\bs{a}}$.
In this setting, $I^+(\bs{a},t)$ and $I^-(\bs{a},t)$ become the
expected rates at which random walkers \emph{attempt to} jump from and jump 
to~$\bs{x}_{\bs{a}}$, and the probability flux~\eqref{eq: J I-} becomes
\[
J(\bs{a},\bs{a}',t)=\frac{Q_i(\bs{x}_{\bs{a}}+\tfrac12h_i\bs{e}_i)}{2d}\Bigl(
    I^-(\bs{a},t)-I^-(\bs{a}',t)\Bigr)\quad\text{if $\bs{a}'=\bs{a}+\bs{e}_i$.}
\]
We then obtain, in place of~\eqref{eq: j hat F},
\[
\hat{\flux}_{\mathfrak{L}}(\bs{x}_{\bs{a}}+\tfrac12h_i\bs{e}_i,z)\cdot\bs{e}_i
+Q_i(\bs{x}_{\bs{a}}+\tfrac12h_i\bs{e}_i)\,\frac{h_i}{2d}
[\Phi(\bs{x}_{\bs{a}}+h_i\bs{e}_i,z)-\Phi(\bs{x}_{\bs{a}},z)]=0,
\]
and therefore, in place of~\eqref{eq: j hat limit},
\begin{equation}
\kappa_{\flux,i}(\bs{x})\,\flux(\bs{x},t)\cdot\bs{e}_i
+\frac{\partial}{\partial x_i}\Bigl(
    \kappap(\bs{x})\,\partial_t^{1-\alpha(\bs{x})}p(\bs{x},t)\Bigr)=0
\quad\text{where}\quad\kappa_{\flux,i}(\bs{x})=\frac{1}{\theta_iQ_i(\bs{x})},
\end{equation}
or equivalently, 
\begin{equation}\label{eq: j grad p}
\kappaj(\bs{x})\,\flux(\bs{x},t)
+\nabla\Bigl(\kappap(\bs{x})\,\partial_t^{1-\alpha(\bs{x})}p(\bs{x},t)\Bigr)=0
\quad\text{where}\quad
\kappaj(\bs{x})=\diag\bigl(\kappa_{\flux,1}(\bs{x}),
\kappa_{\flux,2}(\bs{x}),\ldots,\kappa_{\flux,d}(\bs{x})\bigr).
\end{equation}

\section{Stochastic simulations}\label{sec: stochastic simulations}

In our computations, we use the Mittag--Leffler probability density 
function~\cite{straka2018variable},
\begin{equation}\label{eq: ML psi}
\psi(\bs{x},t)=t^{\alpha(\bs{x})-1}
    E_{\alpha(\bs{x}),\alpha(\bs{x})}\bigl(-t^{\alpha(\bs{x})}\bigr).
\end{equation}
Recalling 
\[
E_{\alpha,\beta}(y)=\sum_{n=0}^\infty\frac{y^n}{\Gamma(\alpha n+\beta)}
\quad\text{and}\quad E_{\alpha}(y)=E_{\alpha,1}(y),
\]
one verifies using $\mathcal{L}_{t\to z}\{t^{\alpha-1}/\Gamma(\alpha)\}=z^{-\alpha}$ that
\begin{equation}\label{eq:MLtimesLaplaceSpaceKernel}
\hat\psi(\bs{x},z)=\frac{z^{-\alpha(\bs{x})}}{1+z^{-\alpha(\bs{x})}},\qquad
\widehat\Psi(\bs{x},z)=\frac{z^{-1}}{1+z^{-\alpha(\bs{x})}},\qquad
\frac{\hat\psi(\bs{x},z)}{\widehat\Psi(\bs{x},z)}=z^{1-\alpha(\bs{x})},
\end{equation}
implying a simple form for the survival function~\eqref{eq: survival}:
\begin{equation}\label{eq:MLwaitingtimeSurvival}
\Psi(\bs{x},t)=E_{\alpha(\bs{x})}\bigl(-t^{\alpha(\bs{x})}\bigr).
\end{equation}
Notice $\int_0^\infty\psi(\bs{x},t)\,\ud t=\hat\psi(\bs{x},0)=1$ as required for a
probability density function, and the asymptotic expansion~\cite[Theorem~1.4]{Podlubny1999} on the negative real axis,
\[
E_{\alpha,\beta}(-y)=\sum_{n=1}^M\frac{(-1)^{n+1}y^{-n}}{\Gamma(\beta-\alpha n)}
+O(y^{-M-1})\quad\text{as $y\to\infty$,}
\]
implies that $\psi$ is a power law:
\[
\psi(\bs{x},t)=\frac{\alpha(\bs{x})t^{-1-\alpha(\bs{x})}}%
{\Gamma\bigl(1-\alpha(\bs{x})\bigr)}+O\bigl(t^{-1-2\alpha(\bs{x})}\bigr)
\quad\text{as $t\to\infty$.}
\]
Indeed, \eqref{eq: power law} is satisfied 
with~$A(\bs{x})=\alpha(\bs{x})/\Gamma\bigl(1-\alpha(\bs{x})\bigr)$, and consequently
$B(\bs{x})=1$ in~\eqref{eq: Psi hat B}.  To generate a random sample~$T$ from the 
rescaled distribution~\eqref{eq: psi tau} based on~\eqref{eq: ML psi}, one takes 
independent random samples  $U$~and $V$ that are uniformly distributed in the 
interval~$(0,1)$, and sets~\cite{fulger2008monte,kozubowski1999univariate}
\begin{equation}\label{eq: sample T}
T=b_\tau(\bs{x})\biggl(\frac{\sin\pi\alpha(\bs{x})}{\tan\pi V\alpha(\bs{x})}
    -\cos\pi\alpha(\bs{x})\biggr)^{1/\alpha(\bs{x})}\log\frac{1}{U}.
\end{equation}

Our algorithm employs a linear ordering of the cells and lattice 
points,  given by a Fortran-style indexing function 
$\idx:\bs{a}\mapsto k$ for~$k\in\{1,2,\ldots,N\}$, that is, we write
$C_k=C_{\bs{a}}$~and $\bs{x}_k=\bs{x}_{\bs{a}}$ if and only if
\[
k = \idx(\bs{a})=\begin{cases}
    a_1&\text{when $d=1$,}\\
    a_1+N_1(a_2-1)&\text{when $d=2$,}\\
    a_1+N_1\bigl((a_2-1)+N_2(a_3-1)\bigr)&\text{when $d=3$.}
\end{cases}
\]

\begin{figure}
\caption{The linear numbering of the points in an $8\times5$ lattice.}
\label{fig: lattice}
\centering
\includegraphics[scale=0.75]{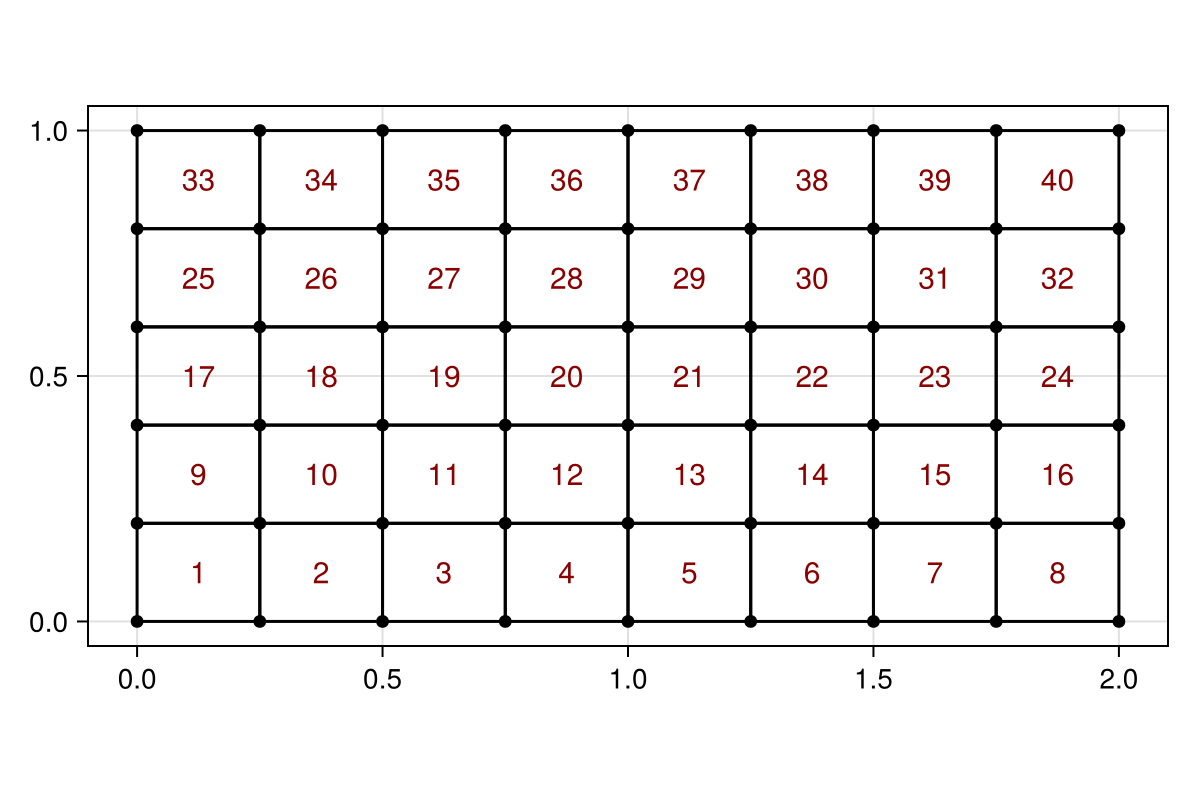}
\end{figure}

\begin{example}\label{ex: idx}
\cref{fig: lattice} shows the linear numbering of the lattice points in the
case $d=2$, $L_1=2$, $L_2=1$, $N_1=8$ and $N_2=5$.  Observe that
\[
\mathcal{N}(20)=(21, 19, 28, 12),\quad
\mathcal{N}(16)=(16, 15, 24, 8),\quad
\mathcal{N}(33)=(34, 33, 33, 25).
\]
\end{example}

Given $\Omega=(0,L_1)\times\cdots\times(0,L_d)$, the fractional 
exponent~$\alpha(\bs{x})$ and the generalised diffusion coefficients 
$\bs{\kappaj}(\bs{x})$~and $\kappap(\bs{x})$, the following steps are carried out 
before beginning the Monte Carlo simulation.
\begin{enumerate}
\item For each axis direction~$i=1$, $2$, \ldots, $d$, choose the number of cells~$N_i$ 
with side length~$h_i=L_i/N_i$.
\item Choose a time scale parameter~$\tau$ satisfying 
$0<\tau\le h_i^2\kappa_{\mathsf{j},i}(\bs{x})$  for all~$i\in\{1,2,\ldots,d\}$~and
$\bs{x}\in\Omega$.
\item Set $t_0(\bs{x})=[2d\kappap(\bs{x})]^{-1/\alpha(\bs{x})}$ so that
\[
b_\tau(\bs{x})=\tau^{1/\alpha(\bs{x})}t_0(\bs{x})=[\tau/(2d\kappap(\bs{x})]^{1/\alpha(\bs{x})},\quad 
\theta_i=h_i^2/\tau,\quad Q_i(\bs{x})=1/\bigl(\theta_i\kappa_{\mathsf{j},i}(\bs{x})\bigr)\le1.
\]
\item Choose the number~$\Nw$ of random walkers.
\item Choose times $0\le t_1<t_2<\cdots<t_M$ at which to compute a snapshot of the
density.
\item Create a data structure to describe the lattice~$\mathfrak{L}$, and in particular
compute the nearest-neighbours~$\mathcal{N}(k)$ for each lattice 
point~$\bs{x}_k\in\mathfrak{L}$.
\item Construct an array~$\mathtt{initial\_loc}$ of length~$N$ and assign
$\mathtt{initial\_loc}_n=k$ where the lattice point~$\bs{x}_k$ is the initial 
location of the $n$th random walker.
\end{enumerate}
We can then use \cref{alg: MC} to compute an $N\times M$ integer array with entries
\[
W_{km}=\text{number of random walkers at $\bs{x}_k$ at time~$t_m$.}
\]
Note that the total number of random walkers should be an invariant, that is, $\sum_{k=1}^NW_{km}=\Nw$
for all~$m$.

\begin{algorithm}
\caption{The Monte Carlo simulation}\label{alg: MC}
\begin{algorithmic}
\State Initialise all $W_{km}$ to zero
\For{$n=1:N$}    
    \State $k\gets\texttt{initial\_loc}_n$
    \State $t\gets 0$
    \State $m\gets1$
    \Loop
        \State Compute $T$ using the formula~\eqref{eq: sample T} with $\bs{x}=\bs{x}_k$
        \State $t\gets t+T$
        \State Choose $k'$ in~$\mathcal{N}(\bs{x}_k)$ at random, with each choice equally likely.
        \If{$k'\ne k$}
            \State Determine the facet~$F_{\bs{a},\bs{e}_i}$ between cells $C_{\bs{a}}$ and 
                $C_{\bs{a}'}$, where $x_{\bs{a}}=\bs{x}_k$ and $x_{\bs{a}'}=\bs{x}_{k'}$
            \State Choose $\texttt{go}\in\{\texttt{true},\texttt{false}\}$ at random, with probability
                $Q_i(\bs{x}_{\bs{a}}+\tfrac12h_i\bs{e}_i)$ for $\texttt{true}$
            \If{\texttt{go}}
                    \While{$m\le M$ and $t_m<t$}
                        \State $W_{km}\gets W_{km}+1$
                        \State $m\gets m+1$
                    \EndWhile
                \State $k\gets k'$
                \If{$m>M$}
                    \State\textbf{break}
                \EndIf
            \EndIf
        \EndIf
    \EndLoop
\EndFor
\end{algorithmic}    
\end{algorithm}

If an initial mass density~$p_0(\bs{x})$ is given, then for step~7 above the number of 
random walkers initially at~$\bs{x}_k$ should be 
$\Nw'p_0(\bs{x}_k)/\sum_{\ell=1}^Np_0(\bs{x}_\ell)$, rounded to the 
nearest whole number, where $\Nw'$ is a target for the number of random walkers.  The 
need for rounding means that the actual number~$\Nw$ of random 
walkers in the simulation can differ slightly from~$\Nw'$.
We repeat \cref{alg: MC} multiple times to obtain independent realisations $W^{(1)}_{km}$,
$W^{(2)}_{km}$, \ldots, $W^{(R)}_{km}$ of the random variable~$W_{km}$ using
the same \texttt{initial\_loc} array, and then compute the sample mean and variance,
\[
\overline{W}_{km}=\frac{1}{R}\sum_{r=1}^R W^{(r)}_{km}\quad\text{and}\quad
\sigma_{km}^2=\frac{1}{R-1}\sum_{r=1}^R\bigl(W^{(r)}_{km}-\overline{W}_{km}\bigr)^2.
\]
After a rescaling involving the total mass~$M=\int_\Omega p_0$, we arrive at an
approximation to the mass density:
\[
p_{\mathfrak{L},\tau,\Nw}(\bs{x}_k,t_m)=\varrho\overline{W}_{km}
\quad\text{where}\quad\varrho=\frac{M}{\Nw h_1h_2\cdots h_d}.
\]
We expect  $p_{\mathfrak{L},\tau,\Nw}(\bs{x}_k,t_m)\approx 
p_{\mathfrak{L},\tau}(\bs{x}_k,t_m)$  with a standard 
error~$\varrho\sigma_{km}=O(\Nw^{-1/2})$.  An additional error from the approximation
$p_{\mathfrak{L},\tau}(\bs{x}_k,t_m)\approx p(\bs{x}_k,t_m)$ should tend to zero 
with $h_i$~and $\tau$.

Simulation can also produce an approximation to the flux.  Consider for
simplicity just the case~$d=1$, and let
\[
V_{km}=(\text{number of walkers jumping from~$C_k$ to~$C_{k+1}$}) 
-(\text{number of walkers jumping from~$C_{k+1}$ to~$C_k$}) 
\]
during the time interval from~$t_m-\tfrac12\Delta t_m$ to~$t_m+\tfrac12\Delta t_m$
(assuming $\tfrac12\Delta t_m<t_m$).
Denoting the sample mean from~$R$ realisations by~$\overline{V}_{km}$, we define
\[
\scalarflux_{\mathfrak{L},\tau,\Nw,\Delta t_m}(x_k,t_m)
=\frac{M\overline{V}_{km}}{\Nw\,\Delta t_m}
\approx\scalarflux_{\mathfrak{L},\tau}(x_k,t_m)\approx\scalarflux(x_k,t_m).
\]

\section{Spatial discretisation by mixed finite elements}\label{sec: mixed FEM}

Consider the system
\begin{equation}\label{eq: system}
\begin{aligned}
\bs{\kappaj}(\bs{x})\,\flux+\nabla\bigl(\kappap(\bs{x})
    \partial_t^{1-\alpha(\bs{x})}p\bigr)&=\bs{0},\\
\frac{\partial p}{\partial t}+\nabla\cdot\flux&=f(\bs{x},t),
\end{aligned}
\end{equation}
where we have generalised the conservation law~\eqref{eq: continuity eqn} by
including a source term~$f$, but left \eqref{eq: j grad p} unchanged.  We also
permit $\Omega$ to be a bounded Lipschitz domain in~$\mathbb{R}^d$, and 
generalise the boundary conditions.  Specifically, let $\partial\Omega$ be the 
disjoint union of $\GammaD$~and $\GammaN$, let  $\bs{n}$  denote the outward unit 
normal vector, and consider the initial-boundary value  problem determined  by the 
system~\eqref{eq: system} for $\bs{x}\in\Omega$ and $0<t\le T$,  subject to 
\begin{equation}\label{eq: conditions}
\begin{aligned}
p&=p_0(\bs{x})&&\text{for $\bs{x}\in\Omega$ when $t=0$,}\\
p&=\gD(\bs{x})&&\text{for $\bs{x}\in\GammaD$ for $0<t\le T$,}\\
\flux\cdot\bs{n}&=\gN(\bs{x})&&\text{for $\bs{x}\in\GammaN$ for $0<t\le T$,}
\end{aligned}
\end{equation}
for given initial data~$p_0$, Dirichlet data~$\gD$ and Neumann data~$\gN$.  
(However, for our numerical examples in \cref{sec: numerical examples} we limit
ourselves to cases in which $\GammaD=\emptyset$, $\gN\equiv0$ and $f\equiv0$.)
Hulianytskyi~\cite{hulianytskyi2020weak} studied the solvability of this problem
in the case $\kappaj(\bs{x})\equiv\bs{I}$ with homogeneous Dirichlet boundary
conditions ($\GammaN=\emptyset$ and $\gD\equiv0$).

Any $C^1$~functions $\bs{v}:\overline{\Omega}\to\mathbb{R}^d$~and 
$w:\overline{\Omega}\to\mathbb{R}$ satisfy the vector field identity 
$\nabla\cdot(w\bs{v})=(\nabla w)\cdot\bs{v}+w\nabla\cdot\bs{v}$ so, by the divergence 
theorem, 
\[
\int_\Omega(\nabla w)\cdot\bs{v}=\int_{\partial\Omega}w(\bs{n}\cdot\bs{v})
-\int_\Omega w\nabla\cdot\bs{v}.
\]
Replacing $w$ with~$\kappap(\bs{x})\partial^{1-\alpha(\bs{x})}p$, we see that the first 
equation  in~\eqref{eq: system} and the second condition in~\eqref{eq: conditions} imply
\begin{equation}\label{eq: weak 1}
\int_\Omega\kappaj\,\flux\cdot\bs{v}
-\int_\Omega\bigl(\kappap\partial_t^{1-\alpha}p\bigr)\,\nabla\cdot\bs{v}
=-\int_{\GammaD}\bigl(\kappap\partial_t^{1-\alpha}\gD\bigr)(\bs{n}\cdot\bs{v})
\quad\text{provided $\bs{n}\cdot\bs{v}=0$ on~$\GammaN$.}
\end{equation}
At the same time, the second equation in~\eqref{eq: system} implies
\begin{equation}\label{eq: weak 2}
\int_\Omega(\nabla\cdot\flux)\,w+\int_\Omega\frac{\partial p}{\partial t}\,w
=\int_\Omega fw.
\end{equation}
Let $L^2(\Omega)$~and $\bs{L}^2(\Omega)$ denote respectively the spaces of 
(time-independent) square-integrable  scalar and vector fields on~$\Omega$, 
and let
\[
\bs{V}(g)=\{\,\bs{v}\in\bs{H}(\div;\Omega):
    \text{$\bs{n}\cdot\bs{v}=g$ on $\GammaN$}\,\}
\]
where
\[
\bs{H}(\div;\Omega)=\{\,\bs{v}\in\bs{L}^2(\Omega):\div\bs{v}\in L^2(\Omega)\,\}.
\]
It is now natural to seek $\flux:(0,T]\to\bs{V}(\gN)$ and $p:[0,T]\to L^2(\Omega)$
such that \eqref{eq: weak 1} holds for all $v\in\bs{V}(0)$, and \eqref{eq: weak 2} holds
for all $w\in L^2(\Omega)$.  In this weak formulation, $\kappaj$~and $\kappap$ must be 
bounded, but need not be differentiable or even continuous.  Likewise, $\alpha(\bs{x})$  
and~$p(\bs{x},t)$ may be discontinuous in~$\bs{x}$.

By extending a known approach to the classical diffusion 
equation~\cite{JohnsonThomee1981,Thomee2006}
we can set up a mixed finite element approximation to the above weak formulation of our
initial-boundary value problem.  Assume now that $\Omega$ is an interval ($d=1$), polygon
($d=2$) or polyhedron ($d=3$), and in the usual way let $\mathcal{T}_h$ be a shape-regular, 
conforming  triangulation of~$\Omega$.   Thus, each $K\in\mathcal{T}_h$ is an 
interval~($d=1$), triangle~($d=2$) or tetrahedron~($d=3$), and 
$h=\max_{K\in\mathcal{T}_h}\diam(K)$.

Let $\Poly_r(K)$ denote the space of functions from~$K$ to~$\mathbb{R}$ that are 
polynomials of degree at most~$r$ in~$\bs{x}$.  A vector field 
$\bs{v}:K\to\mathbb{R}^d$ belongs to the space~$\RT_r(K)$ if
\begin{enumerate}
\item $\bs{v}(\bs{x})=\bs{u}(\bs{x})+w(\bs{x})\bs{x}$ for $\bs{x}\in K$,
\item $u_i\in\Poly_r(K)$ for $1\le i \le d$, and $w\in\Poly_r(K)$,
\item $\bs{n}_K\cdot\bs{v}|_F\in\Poly_r(F)$ for each facet~$F$ of~$K$,
\end{enumerate}
where $\bs{n}_K$ denotes the outward unit normal to~$K$.  The Raviart--Thomas 
space~\cite[p.~85]{BoffiEtAl2013}, \cite[Chap.~3]{Gatica2014} is then defined by
\[
\RT_r(\mathcal{T}_h)=\{\,\bs{v}\in\bs{H}(\div;\Omega):
\text{$\bs{v}|_K\in\RT_r(K)$ for all $K\in\mathcal{T}_h$}\,\}.
\]
We will also require the discontinuous Lagrange space
\begin{equation}\label{eq: space Wh}
W_h=\Lagrange^0_r(\mathcal{T}_h)=\{\,w\in L^2(\Omega):
    \text{$w|_K\in\Poly_r(K)$ for all $K\in\mathcal{T}_h$}\,\},
\end{equation}
and define
\begin{equation}\label{eq: space Vh}
\bs{V}_{\!h}(g_h)=\{\,\bs{v}\in\RT_r(\mathcal{T}_h):
    \text{$\bs{n}\cdot\bs{v}=g_h$ on~$\GammaN$}\,\}
\end{equation}
for a suitable function~$g_h:\GammaN\to\mathbb{R}$ with the property that 
$g_h=\bs{n}\cdot\bs{v}|_{\GammaN}$ for some $\bs{v}\in\RT_r(\mathcal{T}_h)$.  In 
practice, we choose such a function~$\gNh$ that approximates the given Neumann 
data~$\gN$, and also a function~$p_{0h}\in W_h$ that approximates 
the given initial data~$p_0$. For example, we could construct $\gNh$ 
and $p_{0h}$ by interpolation. 

If $\Omega$ is a product of intervals then $\mathcal{T}_h$ may also to be a 
conforming partition in which each~$K\in\mathcal{T}_h$ is a rectangle~($d=2$) or 
rectangular prism~($d=3$).  When~$d=2$, the space~$\RT_r(K)$ consists of the
vector fields $\bs{v}:K\to\mathbb{R}^2$ with components 
satisfying~\cite[p.~97]{BoffiEtAl2013}
\[
v_1\in\Poly_{r+1,r}(K)\quad\text{and}\quad v_2\in\Poly_{r,r+1}(K),
\]
where $\Poly_{m_1,m_2}(K)$ denotes the space of polynomials of degree~$m_i$ 
in~$x_i$ for~$i\in\{1,2\}$.

Our semidiscrete finite element solution consists of two functions
\[
\flux_h:(0,T]\to\bs{V}_{\!h}(\gNh)\quad\text{and}\quad p_h:[0,T]\to W_h
\]
that satisfy
\begin{equation}\label{eq: mixed FEM}
\begin{aligned}
\int_\Omega\kappaj\,\flux_h\cdot\bs{v}
    -\int_\Omega\bigl(\kappap\partial_t^{1-\alpha}p_h\bigr)\,\nabla\cdot\bs{v}
    &=-\int_{\GammaD}\bigl(\kappap\partial_t^{1-\alpha}\gD\bigr)(\bs{n}\cdot\bs{v})
    &&\text{for all $\bs{v}\in\bs{V}_{\!h}(0)$,}\\
\int_\Omega(\nabla\cdot\flux_h)\,w+\int_\Omega\,\frac{\partial p_h}{\partial t}\,w
    &=\int_\Omega fw&&\text{for all $w\in W_h$,}
\end{aligned}
\end{equation}
together with the initial condition $p_h(0)=p_{0h}$.  We remark that, since we 
assume $\gD$ does not depend on~$t$, the fractional 
derivative~$\partial_t^{1-\alpha(\bs{x})}\gD(\bs{x})
=\gD(\bs{x})\,t^{\alpha(\bs{x})-1}/\Gamma\bigl(\alpha(\bs{x})\bigr)$ has a simple
form.  Also, for
any element~$K\in\mathcal{T}_h$, by choosing $w$ to be the indicator function of~$K$ we 
see from the second equation in~\eqref{eq: mixed FEM} that
\[
\frac{d}{dt}\int_Kp_h+\int_{\partial K}\flux_h\cdot\bs{n}=\int_Kf,
\]
showing that the finite element discretisation is locally mass-preserving.

Let $\{\,\bs{\phi}_k:k\in N_J\,\}$ be a basis for~$\RT_r(\mathcal{T}_h)$ and
$\{\,\psi_k:k\in N_P\,\}$ a basis for~$\Lagrange^0_r(\mathcal{T}_h)$, so that
the finite element solution admits the representation
\begin{equation}\label{eq: semidiscrete solution}
\flux_h(\bs{x},t)=\sum_{k\in N_J}J_k(t)\bs{\phi}_k(\bs{x})
\quad\text{and}\quad
p_h(\bs{x},t)=\sum_{k\in N_P}P_k(t)\psi_k(\bs{x)}.
\end{equation}
Denote by $\NfreeJ$ the subset of $N_J$ consisting of the indices for the degrees of
freedom in~$\bs{V}_{\!h}(\gNh)$, and by $\NfixJ=N_J\setminus\NfreeJ$ the index set for
the $J_k$ whose values are fixed by the Neumann data~$\gNh$.  In this way, the vectors
$\bs{J}(t)=[J_k(t)]_{k\in N_J}$ and $\bs{P}(t)=[P_k(t)]_{k\in N_P}$ satisfy the following
system of integrodifferential equations:
\begin{equation}\label{eq: matrix semidiscrete}
\begin{aligned}
\bs{M}\bs{J}(t)-\frac{d}{dt}\int_0^t\bs{B}(t-s)\bs{P}(s)\,\ud s&=-\GD(t),\\
\bs{C}\bs{J}(t)+\bs{D}\,\frac{d\bs{P}}{dt}&=\bs{F}(t).
\end{aligned}    
\end{equation}
Here,  the matrix entries are
\[
\begin{aligned}
M_{kl}&=\int_{\bs{x}\in\Omega}\kappaj(\bs{x})\,\bs{\phi}_l(\bs{x})\cdot\bs{\phi}_k(\bs{x})
&&\text{for $k\in\NfreeJ$ and $l\in N_J$,}\\
B_{kl}(t)&=\int_{\bs{x}\in\Omega}\kappap(\bs{x})\,
\frac{t^{\alpha(x)-1}}{\Gamma\bigl(\alpha(\bs{x})\bigr)}\,\psi_l(\bs{x})
    \nabla\cdot\bs{\phi}_k(\bs{x})
&&\text{for $k\in\NfreeJ$ and $l\in N_P$},\\
C_{kl}&=\int_{\bs{x}\in\Omega}\bigl(\nabla\cdot\bs{\phi}_l(\bs{x})\bigr)\psi_k(\bs{x})
&&\text{for $k\in N_P$ and $l\in N_J$},\\
D_{kl}&=\int_{\bs{x}\in\Omega}\psi_l(\bs{x})\psi_k(\bs{x})
&&\text{for $k\in N_P$ and $l\in N_P$,}
\end{aligned}
\]
and the vectors $\GD(t)$~and $\bs{F}(t)$ have components
\[
\begin{aligned}
G_{\mathrm{D},k}(t)&=\int_{\bs{x}\in\GammaD}\kappap(\bs{x})\,
\frac{t^{\alpha(x)-1}}{\Gamma\bigl(\alpha(\bs{x})\bigr)}\,\gD(\bs{x})\,
    \bs{n}(\bs{x})\cdot\bs{\phi}_k(\bs{x})&&\text{for $k\in\NfreeJ$,}\\
F_k(t)&=\int_{\bs{x}\in\Omega}f(\bs{x},t)\psi_k(\bs{x})\,\ud x
&&\text{for $k\in N_P$.}
\end{aligned}
\]
In addition, $\bs{P}$ must satisfy the initial condition
\[
\bs{P}(0)=\bs{P}_0=[P_{0k}]_{k\in N_P}\quad\text{where}\quad 
p_{0h}(\bs{x})=\sum_{k\in N_S}P_{0k}\psi_k(\bs{x}),
\]
and, writing $\Jfree(t)=[J_k(t)]_{k\in\NfreeJ}$ and $\Jfix(t)=[J_k(t)]_{k\in\NfixJ}$, the
Neumann boundary condition is enforced by requiring
\[
\Jfix(t)=\GN\quad\text{for $0<t\le T$,}
\]
where the components of the (constant) vector~$\GN$ will depend on~$\gNh$ and the nature
of the degrees of freedom in the Raviart--Thomas elements.  It follows that
$\bs{M}\bs{J}=\Mfree\Jfree+\Mfix\Jfix$ for 
$\Mfree=[M_{kl}]_{k\in\NfreeJ,l\in\NfreeJ}$~and 
$\Mfix=[M_{kl}]_{k\in\NfreeJ,l\in\NfixJ}$, so the first equation 
in~\eqref{eq: matrix semidiscrete} is equivalent to
\begin{equation}\label{eq: reduced equation 1}
\Mfree\Jfree(t)-\frac{d}{dt}\int_0^t\bs{B}(t-s)\bs{P}(s)\,\ud s=-\GD(t)-\Mfix\GN.
\end{equation}
Similarly, the second equation is equivalent to
\begin{equation}\label{eq: reduced equation 2}
\Cfree\Jfree(t)+\bs{D}\,\frac{d\bs{D}}{dt}=\bs{F}(t)-\Cfix\GN,
\end{equation}
for $\Cfree=[C_{kl}]_{k\in N_P,l\in\NfreeJ}$ and
$\Cfix=[C_{kl}]_{k\in N_P,l\in\NfixJ}$.

\begin{example}\label{ex: matrices 1D}
Consider the simplest case~$d=1$~and $r=0$, so that $\mathcal{T}_h$ is defined by a grid 
$0=x_0<x_1<x_2<\cdots<x_5=L$ with~$h_k=x_k-x_{k-1}$, and $\RT_0(\mathcal{T}_h)$ is just 
the corresponding space of continuous piecewise-linear functions, whereas
$\Lagrange^0_0(\mathcal{T}_h)$ is the space of piecewise-constant functions.   Assuming
homogeneous Neumann boundary conditions
\[
J(0)=0
\quad\text{and}\quad 
J(L)=0
\]
it follows that $\NfreeJ=\{1,2,3,4\}$,  $\NfixJ=\{0,5\}$ and $N_P=\{1,2,3,4,5\}$.  
Choose $\phi_k$ to be the  usual hat function centred on~$x_k$, so that
$\phi_k(x_j)=\delta_{jk}$, and define 
$\psi_k(x)=1$ for~$x_{k-1}<x<x_k$ 
and zero elsewhere.  If $\kappa_{\scalarflux}$ is constant, we find that the
associated mass matrix is
\[
\Mfree=\frac{\kappa_{\scalarflux}}{6}\begin{bmatrix}
2(h_1+h_2)&h_2       &\cdot     &\cdot     \\
h_2       &2(h_2+h_3)&h_3       &\cdot     \\
\cdot     &h_3       &2(h_3+h_4)&h_4       \\
\cdot     &\cdot     &h_4       &2(h_4+h_5) \end{bmatrix},
\]
with
\[
\bs{B}(t)=\begin{bmatrix}
d_1(t)&-d_2(t)&\cdot  &\cdot  &\cdot\\
\cdot & d_2(t)&-d_3(t)&\cdot  &\cdot\\
\cdot &\cdot  & d_3(t)&-d_4(t)&\cdot\\
\cdot &\cdot  &\cdot  & d_4(t)&-d_5(t)\end{bmatrix}
\quad\text{where}\quad d_k(t)=\frac{1}{h_k}\int_{x_{k-1}}^{x_k}\kappap(x)\,
\frac{t^{\alpha(x)-1}}{\Gamma\bigl(\alpha(x)\bigr)}\,\ud x,
\]
and
\[
\Cfree=\begin{bmatrix}
 1   &\cdot&\cdot&\cdot\\
-1   & 1   &\cdot&\cdot\\
\cdot&-1   & 1   &\cdot\\
\cdot&\cdot&-1   & 1\\
\cdot&\cdot&\cdot&-1\end{bmatrix},\qquad
\bs{D}=\begin{bmatrix}
h_1  &\cdot&\cdot&\cdot&\cdot\\
\cdot&h_2  &\cdot&\cdot&\cdot\\
\cdot&\cdot&h_3  &\cdot&\cdot\\
\cdot&\cdot&\cdot&h_4  &\cdot\\
\cdot&\cdot&\cdot&\cdot&h_5 \end{bmatrix}.
\]
\end{example}
\section{Time discretisation via Laplace Transformation and Quadrature}\label{sec: time discretisation}
We see from~\eqref{eq: mixed FEM} that the Laplace transforms of the semidiscrete finite
element solution satisfy
\begin{equation}\label{eq: Laplace FEM}
\begin{aligned}
\int_\Omega\kappaj\,\hat\flux_h(z)\cdot\bs{v}
    -\int_\Omega\bigl(\kappap z^{1-\alpha}\hat p_h(z)\bigr)\,\nabla\cdot\bs{v}
    &=-\int_{\GammaD}\bigl(\kappap z^{1-\alpha}\gD\bigr)(\bs{n}\cdot\bs{v})
    &&\text{for all $\bs{v}\in\bs{V}_{\!h}(0)$,}\\
\int_\Omega\bigl(\nabla\cdot\hat\flux_h(z)\bigr)\,w+\int_\Omega\,
    z\hat p_h(z)\,w
    &=\int_\Omega p_0\,w+\int_\Omega fw&&\text{for all $w\in W_h$,}
\end{aligned}
\end{equation}
or equivalently, in matrix form following \eqref{eq: reduced equation 1}~and
\eqref{eq: reduced equation 2},
\begin{equation}\label{eq: Laplace matrix}
\begin{aligned}
\Mfree\Jhatfree(z)-z\Bhat(z)\widehat{\bs{P}}(z)&=-\GhatD(z)-z^{-1}\Mfix\GN,\\
\Cfree\Jhatfree(z)+z\bs{D}\widehat{\bs{P}}(z)&=\bs{D}\bs{P}_0+\widehat{\bs{F}}(z)
    -z^{-1}\Cfix\GN.
\end{aligned}
\end{equation}
Since the functions in~$W_h$ need not be continuous, we can always ensure that
each $\psi_k$ has support in only a single element and consequently that the 
matrix~$\bs{D}$ is block diagonal. The inverse  matrix~$\bs{D}^{-1}$ then
has the same block diagonal structure and can be computed 
cheaply.  The second equation in~\eqref{eq: Laplace matrix} implies that
\begin{equation}\label{eq: Phat P0}
z\widehat{\bs{P}}(z)=\bs{P}_0+\bs{D}^{-1}\bigl(\widehat{\bs{F}}(z)
    -\Cfree\Jhatfree(z)-z^{-1}\Cfix\GN\bigr),
\end{equation}
which allows us to eliminate~$\widehat{\bs{P}}(z)$ from the first equation, yielding
\begin{equation}\label{eq: J hat equation}
\bigl(\Mfree+\bs{A}(z)\bigr)\Jhatfree(z)
    =\Bhat(z)\bs{P}_0+\Bhat(z)\bs{D}^{-1}\widehat{\bs{F}}(z)-\GhatD(z)
        -z^{-1}\bigl(\Mfix+\Bhat(z)\bs{D}^{-1}\Cfix\bigr)\GN.
\end{equation}
where
\[
\bs{A}(z)=\Bhat(z)\bs{D}^{-1}\Cfree.
\]
By solving \eqref{eq: J hat equation} we can compute $\Jhatfree(z)$ at any
point~$z$ in the complex plane, provided the matrix $\Mfree+\bs{A}(z)$
is non-singular.  Once $\Jhatfree(z)$ is found, $\widehat{\bs{P}}(z)$ is
obtained via \eqref{eq: Phat P0}.

\begin{example}\label{ex: A(z) in 1D}
For the case described above in \cref{ex: matrices 1D}, we find that
\[
\bs{A}(z)=\begin{bmatrix}
  \hat d_1(z)h_1^{-1}+\hat d_2(z)h_2^{-1}&-\hat d_2(z)h_2^{-1}&\cdot&\cdot\\
-\hat d_2(z)h_2^{-1}&\hat d_2(z)h_2^{-1}+\hat d_3(z)h_3^{-1}
    &-\hat d_3(z)h_3^{-1}&\cdot\\
\cdot&-\hat d_3(z)h_3^{-1}&\hat d_3(z)h_3^{-1}+\hat d_4(z)h_4^{-1}
    &-\hat d_4(z)h_4^{-1}\\
\cdot&\cdot&-\hat d_4(z)h_4^{-1}
    &\hat d_4(z)h_4^{-1}+\hat d_5(z)h_5^{-1}\end{bmatrix},
\]
with 
\[
\hat d_k(z)=\frac{1}{h_k}\int_{x_{k-1}}^{x_k}\kappap(x)\,z^{-\alpha(x)}\,\ud x.
\]
In the special case when $\kappap$~and $\alpha$ are constant, 
$\hat d_k(z)=\kappap\,z^{-\alpha}$ so
\begin{equation}\label{eq: special B A z}
\Bhat(z)=\kappa_pz^{-\alpha}(\Cfree)^\top 
\quad\text{and}\quad
\bs{A}(z)=z^{-\alpha}\Atilde
\end{equation}
where
\[
\Atilde=\kappap(\Cfree)^\top\bs{D}^{-1}\Cfree=\kappap\begin{bmatrix}
h_1^{-1}+h_2^{-1}&-h_2^{-1}&\cdot&\cdot\\
-h_2^{-1}&h_2^{-1}+h_3^{-1} &-h_3^{-1}&\cdot\\
\cdot&-h_3^{-1}&h_3^{-1}+h_4^{-1} &-h_4^{-1}\\
\cdot&\cdot&-h_4^{-1} &h_4^{-1}+h_5^{-1}\end{bmatrix}.
\]
\end{example}

Resolvent estimates~\cite{McLeanThomee2010} show that if $\alpha$~and $\kappap$ are 
constant then $\hat p(x,z)$ is analytic for~$|\arg z|<\pi-\delta$ for some~$\delta$
in the range~$0<\delta<\pi/2$.  The
next lemma shows that the same holds for~$\hat p_h(x,z)$ in 1D since, with the notation 
of~\cref{ex: A(z) in 1D}, we have
$\Mfree+\bs{A}(z)=z^{-\alpha}(z^\alpha\Mfree+\Atilde)$.

\begin{lemma}
Assume that $|\arg z|\le\pi-\delta$ for some angle~$\delta$ in the
range $0<\delta<\pi/2$. If $\bs{M}$, $\bs{A}\in\mathbb{R}^{n\times n}$ 
are symmetric and  positive-definite, then $z\bs{M}+\bs{A}$ is 
non-singular and
\[
\|(z\bs{M}+\bs{A})^{-1}\bs{v}\|_{\bs{M}}
    \le\frac{\|\bs{v}\|_{\bs{M}^{-1}}}{|z|\sin\delta}
\quad\text{for $\bs{v}\in\mathbb{C}^n$,}
\]
where the norms are defined by 
\[
\|\bs{w}\|_{\bs{M}}^2=\bs{w}^*\bs{M}\bs{w}
\quad\text{and}\quad
\|\bs{v}\|_{\bs{M}^{-1}}^2=\bs{v}^*\bs{M}^{-1}\bs{v}
\quad\text{for $\bs{v}$, $\bs{w}\in\mathbb{C}^n$.}
\]
\end{lemma}
\begin{proof}
See Le Gia and Mclean~\cite[Lemma~1]{LeGiaMcLean2011} for a proof in the special
case when $\bs{A}=\bs{I}$ is the identity matrix.  To treat the general case,
let $\Atilde=\bs{M}^{-1/2}\bs{A}\bs{M}^{-1/2}$,  so that 
$z\bs{M}+\bs{A}=\bs{M}^{1/2}(z\bs{I}+\Atilde)\bs{M}^{1/2}$ and thus
$(z\bs{M}+\bs{A})^{-1}=\bs{M}^{-1/2}(z\bs{I}+\Atilde)^{-1}\bs{M}^{-1/2}$.
It follows that
\[
\|(z\bs{M}+\bs{A})^{-1}\bs{v}\|_{\bs{M}}
=\bigl\|\bs{M}^{1/2}(z\bs{M}+\bs{A})^{-1}\bs{v}\bigr\|
=\bigl\|(z\bs{I}+\Atilde)^{-1}\bs{M}^{-1/2}\bs{v}\bigr\|
\le\frac{\bigl\|\bs{M}^{-1/2}\bs{v}\bigr\|}{|z|\sin\delta}
=\frac{\|\bs{v}\|_{\bs{M}^{-1}}}{|z|\sin\delta}
\]
when $|\arg(z)|\le\pi-\delta$.
\end{proof}

We will proceed on the assumption that $\bigl(\Mfree+\bs{A}(z)\bigr)^{-1}$ exists and
is analytic and suitably bounded in a sector~$|\arg z|<\pi-\delta$ for a sufficiently 
small~$\delta>0$. To recover $\bs{P}(t)$ from $\widehat{\bs{P}}(z)$, recall the Laplace 
inversion formula
\[
\bs{P}(t)=\frac{1}{2\pi\ui}\int_\Gamma\ue^{zt}\widehat{\bs{P}}(z)\,\ud z
\quad\text{for $0<t<\infty$,}
\]
where the contour~$\Gamma$ must pass to the right of the 
sector~$|\arg z|\le\pi-\delta$ with $\Im(z)$ increasing.  Following
L\'opez-Fern\'andez and Palencia~\cite{LopezFernandezPalencia2004},
we choose $\Gamma$ to be the curve with parametric representation
\[
z(\xi)=\mu\bigl(1+\sin(\ui\xi-\beta)\bigr)\quad\text{for $-\infty<\xi<\infty$,}
\]
that is,
\begin{align*}
\Re(z)&=\mu(1-\sin\beta\,\cosh\xi),\\
\Im(z)&=\mu\cos\beta\,\sinh\xi,
\end{align*}
which is the left branch of an hyperbola with asymptotes
$\Im(z)=\pm\bigl(\Re(z)-\mu\bigr)\cot\beta$.  In this way,
\[
\bs{P}(t)=\frac{1}{2\pi\ui}\int_{-\infty}^\infty\ue^{z(\xi)t}
    \widehat{\bs{P}}\bigl(z(\xi)\bigr)z'(\xi)\,\ud\xi,
\]
where the integrand exhibits a double exponential decay because
$\Re{z(\xi)t}\approx-\tfrac12\mu t\sin\beta\,\ue^{|\xi|}$ when~$|\xi|$ is large.
By applying an equal-weight quadrature rule
\[
\int_{-\infty}^\infty f(\xi)\,\ud \xi\approx\sum_{n=-\NQ}^{\NQ}f(\xi_n)\,\Delta\xi,
\qquad\xi_n=n\,\Delta\xi,
\]
we arrive at the approximation
\[
\bs{P}(t)\approx\bs{P}_{\NQ}(t)\equiv\frac{1}{2\pi\ui}
\sum_{n=-\NQ}^{\NQ}\ue^{z_nt}\widehat{\bs{P}}(z_n)
    z_n'\,\Delta\xi,\qquad z_m=z(\xi_m),\qquad z'_m=z'(\xi_m). 
\]

\begin{figure}
\caption{Quadrature points using the parameter values~\eqref{eq: optimal parameters} for
three values of~$t$ when $N_Q=10$.}\label{fig: quadrature points}
\centering
\includegraphics[scale=0.6]{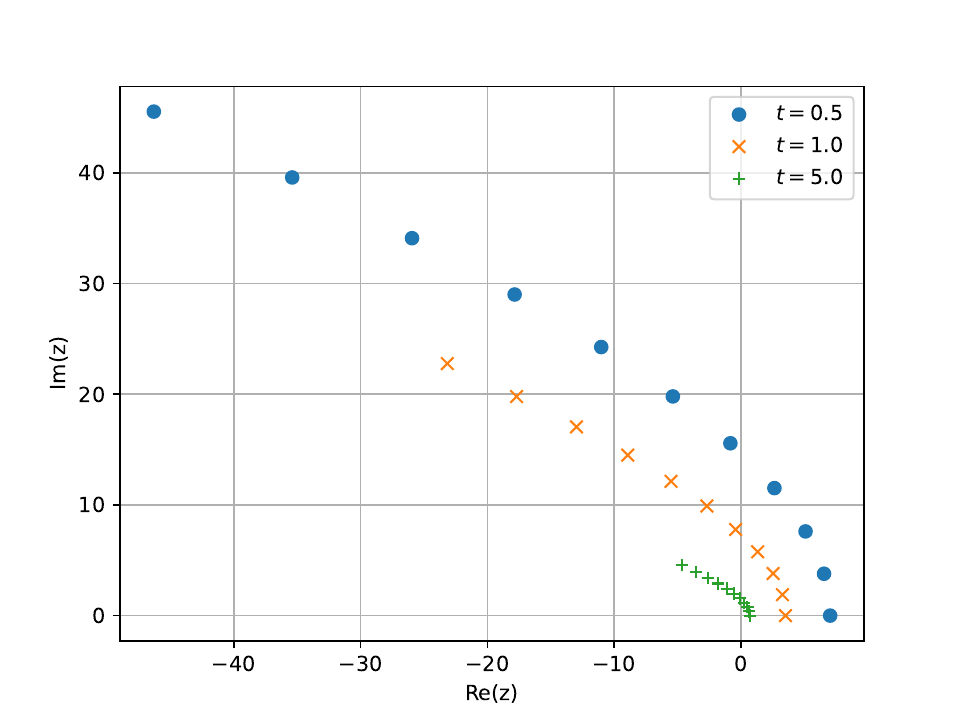}
\end{figure}

Since $z(-\xi)=\overline{z(\xi)}$ and $z'(-\xi)=-\overline{z'(\xi)}$, and since 
$\hat p(\bar z)=\overline{p(z)}$ because $p$ is real-valued,  it follows that
\[
z_{-n}=\overline{z_n},\qquad z'_{-n}=-\overline{z'_n},\qquad 
\widehat{\bs{P}}(z_{-n})=\overline{\bs{P}(z_n)}.
\]
Therefore, after computing $\widehat{\bs{P}}(z_n)$ for $0\le n\le N_Q$ we arrive at
the approximation
\begin{equation}\label{eq: P NQ}
\bs{P}(t)\approx\bs{P}_{\NQ}(t)=\frac{\Delta\xi}{\pi}\Im\biggl(\tfrac12\ue^{z_0t}\widehat{\bs{P}}(z_0)z'_0
    +\sum_{n=1}^{\NQ}\ue^{z_nt}\widehat{\bs{P}}(z)z'_n\biggr).
\end{equation}
Weideman and Trefethen~\cite[p.~1349]{WeidemanTrefethen2007} showed that the parameter choices
\begin{equation}\label{eq: optimal parameters}
\mu=4.4921\,\frac{N_Q}{t},\qquad\beta=1.1721,\qquad\Delta\xi=\frac{1.0818}{N_Q},
\end{equation}
minimise a bound for the quadrature error, resulting in convergence of 
order~$(10.2)^{-N_Q}$. \cref{fig: quadrature points} shows the points~$z_n$ 
produced using these parameter values for three choices of~$t$ when~$N_Q=10$.  
We can compute~$\bs{J}_{\NQ}(t)$ in the same way via the analogous quadrature sum 
involving $\widehat{\bs{J}}(z_n)$ for~$0\le n\le N_Q$.
\section{Numerical Examples}\label{sec: numerical examples}

The following computations were performed on a desktop computer with an AMD Ryzen 7 9700X
processor and 32~GB of RAM. The source code is hosted on Github~\cite{McLean2026}.

\subsection{Problems in 1D}
Throughout this subsection, the spatial domain is an interval~$\Omega=(0,L)$ and we impose
zero-flux boundary conditions $\scalarflux(0,t)=0=\scalarflux(L,t)$. Let 
$p_{h,\NQ}(x,t)$~and $\scalarflux_{h,\NQ}(x,t)$ denote the fully-discrete finite 
element (FE) solutions whose nodal values are the components of $\bs{P}_{\NQ}(t)$~and 
$\bs{J}_{\NQ}(t)$.    As in \cref{sec: stochastic simulations}, 
$p_{\mathfrak{L},\tau,\Nw}(x,t)$~and
$\scalarflux_{\mathfrak{L},\tau,\Nw}(x,t)$ denote Monte Carlo (MC) solutions using a
lattice~$\mathfrak{L}$ with time scale parameter~$\tau$ and $\Nw$~random walkers.
Unless explicitly indicated otherwise:
\begin{itemize}
\item the finite elements coincide with the lattice cells ($N_x=N$ and $h=h_1$);
\item the FE method uses lowest-order elements, so $p_{h,\NQ}$ is piecewise
constant and $\mathsf{j}_{h,\NQ}$ is piecewise linear, as functions of~$x$;
\item the MC method computes the average and standard error from~$R=8$ independent
realisations, each with $\Nw=10^6$ random walkers;
\item when $\kappa_{\scalarflux}(x)\equiv1$ we put $\tau=h_1^2$ so $\theta_1=1$ and 
hence the transit probability~$Q_1(x)\equiv1$.
\end{itemize}

\begin{table}
\caption{Results for FE method in \cref{ex: simple 1D} when~$t=1$.}
\label{tab: FE convergence}    
\centering
\renewcommand{\arraystretch}{1.2}\
\texttt{
\begin{tabular}{rr|rr|rr}
     &     &\multicolumn{2}{c|}{$\epsilon_1$}&
\multicolumn{2}{c}{$\epsilon_2$}\\
\hline
$N_x$&$N_Q$&\textrm{Error}&\textrm{Rate}&\textrm{Error}&\textrm{Rate}\\
\hline
  20&   10&   5.60e-04&       &   1.04e-04&       \\
  40&   10&   1.40e-04&  1.996&   2.60e-05&  1.999\\
  80&   10&   3.51e-05&  1.999&   6.49e-06&  2.000\\
 160&   10&   8.78e-06&  2.000&   1.62e-06&  2.000\\
 320&   10&   2.19e-06&  2.000&   4.06e-07&  2.000\\
\hline 
\hline
$N_x$&$N_Q$&\textrm{Error}&\textrm{Ratio}&\textrm{Error}&\textrm{Ratio}\\
\hline
 1280&    2&   2.16e-02&       &   5.03e-03&       \\
1280&    3&   1.90e-03&  11.38&   7.87e-05&  63.89\\
1280&    4&   1.87e-04&  10.15&   4.19e-05&   1.88\\
1280&    5&   1.86e-05&  10.03&   7.40e-06&   5.66\\
1280&    6&   1.98e-06&   9.43&   7.21e-07&  10.26\\
1280&    7&   3.20e-07&   6.17&   1.76e-08&  40.95\\   
\end{tabular}
}
\end{table}

\begin{table}
\caption{Results for MC method in \cref{ex: simple 1D} when~$t=1$.}
\label{tab: MC convergence}
\centering
\texttt{
\begin{tabular}{cr|cc|cc|r}
$N_x$&\multicolumn{1}{c|}{$\Nw$}&$\epsilon_3$&$\sigma_3$&
$\epsilon_4$&$\sigma_4$&\textrm{seconds}\\
\hline
  16&     10,000&   2.27e-02&  0.049&   1.41e-01&  0.081&     0.08\\
  16&     40,000&   1.24e-02&  0.021&   1.33e-01&  0.042&     0.11\\
  16&    160,000&   5.65e-03&  0.018&   1.28e-01&  0.016&     0.37\\
  16&    640,000&   4.44e-03&  0.008&   1.30e-01&  0.008&     1.47\\
  16&  2,560,000&   2.24e-03&  0.003&   1.29e-01&  0.004&     5.88\\
  16& 10,240,000&   1.57e-03&  0.002&   1.30e-01&  0.003&    23.44\\
\hline
\hline
  10&   2,000,000&   3.29e-03&  0.003&   1.70e-01&  0.007&     1.91\\
  20&   2,000,000&   1.87e-03&  0.005&   1.98e-01&  0.011&     7.11\\
  40&   2,000,000&   3.29e-03&  0.010&   1.77e-01&  0.020&    27.95\\
  80&   2,000,000&   8.31e-03&  0.012&   1.21e-01&  0.030&   112.21\\
\end{tabular}
}
\end{table}

\begin{example}\label{ex: simple 1D}
To gauge the accuracy of the FE and MC schemes, we start with the 1D problem 
for which
\[
\Omega=(0,\pi),\quad\kappap(x)\equiv1,\quad\kappa_{\scalarflux}(x)\equiv1,\quad p_0(x)=1+\cos(x),
\]
and assume a constant exponent~$\alpha=0.5$.  The exact solution is then given by
$p(x,t)=1+E_\alpha(-t^\alpha)\cos(x)$ and
$\scalarflux(x,t)=t^{\alpha-1}E_{\alpha,\alpha}(-t^\alpha)\sin(x)$.  Notice that
$\scalarflux(x,t)$ blows up as~$t\to0^+$.

We define a uniform mesh on~$[0,L]$ with nodes~$x_k=kh$ for~$h=L/N_x$, and let
$x_{k-1/2}=\tfrac12(x_k+x_{k-1})$ denote the midpoint of the $k$th subinterval.
\cref{tab: FE convergence} shows values of the following measures of the FE error when~$t=1$:
\begin{equation}\label{eq: errors}
\begin{aligned}
\epsilon_1&=\epsilon_1(N_x,\NQ,t)=\max_{1\le k\le N_x}|p_{h,\NQ}(x_{k-1/2},t)-p(x_{k-1/2},t)|,\\
\epsilon_2&=\epsilon_2(N_x,\NQ,t)=\max_{0\le k\le N_x}|\,\mathsf{j}_{h,\NQ}(x_k,t)-\mathsf{j}(x_k,t)|.
\end{aligned}
\end{equation}
In the top part of the table, we refine the spatial grid whilst keeping the number of
quadrature points fixed at~$\NQ=10$, and observe $\epsilon_m(N_x,\NQ,t)=O(N_x^{-2})=O(h^2)$
for $m\in\{1,2\}$. In the bottom part of the table, we increase $\NQ$ whilst keeping 
the spatial grid fixed, and observe $\epsilon_m(N_x,\NQ)=O(\rho^{-\NQ})$ for a 
ratio~$\rho\approx10$, albeit with erratic behaviour in the case~$m=2$.  Since the uniform error 
using piecwise constant approximation is at best $O(h)$, it follows that $p_{h,\NQ}$ 
is \emph{superconvergent} at the midpoints~$x_{k-1/2}$.  (If desired, 
\emph{uniformly} second-order convergence could be achieved by linear interpolation 
between the values of~$p_h$ at the midpoints.)

The same problem was solved using the MC algorithm. \cref{tab: MC convergence} shows
\begin{align*}
\epsilon_3&=\epsilon_3(N,\Nw,t)=\max_{1\le k\le N}
    \bigl|p_{\mathfrak{L},\tau,\Nw}(x_{k-1/2},t)-p(x_{k-1/2},t)\bigr|,\\
\epsilon_4&=\epsilon_4(N,\Nw,t)=\max_{1\le k\le N}
    \bigl|\scalarflux_{\mathfrak{L},\tau,\Nw,\Delta t}(x_k,t)-\scalarflux(x_k,t)\bigr|,
\end{align*}
again at the time~$t=1$, along with the corresponding standard errors $\sigma_4$~and 
$\sigma_5$. (Beware: the midpoint~$x_{k-1/2}$ is now denoting the 
lattice point for the $k$th cell.)
In the top part of the table, the lattice is fixed with~$N_x=16$, the number~$\Nw$ of 
random walkers is successively increased by a factor of~$4$, starting with~$\Nw=10,000$,
and the flux is sampled over a time interval of length~$\Delta t=0.1$.
As expected the standard errors $\sigma_3$~and $\sigma_4$ decay like $O(\Nw^{-1/2})$,
but note that these are measures of how $p_{\mathfrak{L},\tau,\Nw}$~ and
$\scalarflux_{\mathfrak{L},\tau,\Nw,\Delta t}$ differ from the corresponding expected values 
$p_{\mathfrak{L},\tau}$~and $\scalarflux_{\mathfrak{L},\tau}$ 
from~\cref{sec: diffusion limit}, whereas the errors $\epsilon_4$~and $\epsilon_5$ are 
measured with respect to the diffusion limits (that is, with respect to the exact 
solutions of the initial boundary-value problem).  The two errors for the MC density, 
$\epsilon_3$~and  $\sigma_3$, are comparable, but for the flux we observe that 
$\epsilon_4$ stagnates, suggesting that the lattice spacing~$h$ is too large.

In the bottom part of the \cref{tab: MC convergence}, the number of random walkers~$\Nw$ 
is fixed at~$2\times10^6$
and the number of lattice points is successively increased by a factor of~$2$, starting
with $N_x=10$.  We also reduce $\Delta t$ by a factor of~$2$ at each step, starting 
at~$\Delta t=0.1$ when~$N_x=10$.   The final column of the table shows the corresponding
run time, with each realisation computed in a separate thread, one for each of the eight 
CPU cores.   The run time grows 
roughly in proportion to~$\Nw$ in the top part of the table, and roughly in proportion
to~$N_x^2$ in the bottom half.  The latter behaviour reflects the fact that doubling~$N_x$
reduces $\tau$ by a factor of~$4$.   For comparison, the longest runtime for 
the FE solver (required for the final row of \cref{tab: FE convergence}) was only about
three milliseconds.  Despite the rather disappointing convergence behaviour 
of the Monte Carlo scheme, due in part to $\sigma_3$~and $\sigma_4$ increasing with~$N_x$,  
the FE and MC solutions below (which use only coarse grids) agree quite well to 
graphical accuracy.  
\end{example}

\begin{figure}
\caption{The density computed by the FE and MC  schemes for the problem 
in~\cref{ex: linear alpha 1D}.}
\label{fig: linear alpha 1D}
\centering
\includegraphics[scale=0.7]{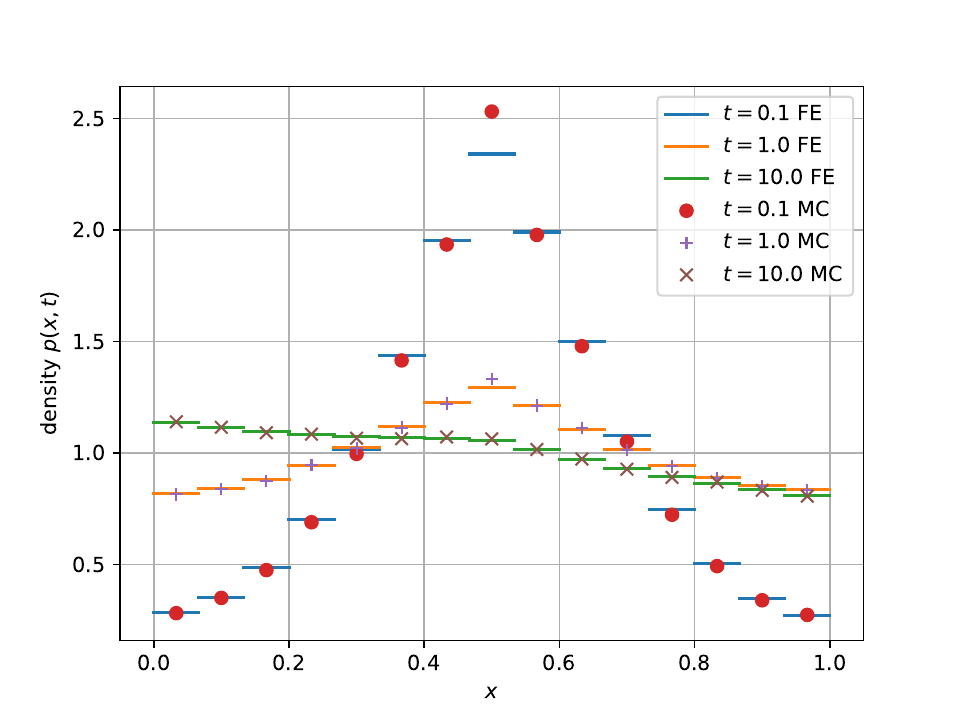}
\end{figure}

\begin{example}\label{ex: linear alpha 1D}
Suppose now that
\[
\Omega=(0,1),\quad\kappap(x)\equiv0.1,\quad\kappa_{\scalarflux}(x)\equiv1,\quad
\alpha(x)=0.6+0.15\,x,\quad p_0(x)=\begin{cases}
    1/h&\text{for $x\in\Kmid$,}\\
    0&\text{otherwise,}
\end{cases}
\]
where $\Kmid=[x_{k^*-1},x_{k^*}]$ with~$k^*=(N+1)/2$ is the middle element/cell
for an odd number~$N=N_x$. \cref{fig: linear alpha 1D} compares the FE
density~$p_{h,\NQ}$ with the MC density~$p_{\mathfrak{L},\tau,\Nw}$
when $N=15$. We observe close agreement except  at~$x=0.5$ when~$t=0.1$, 
reflecting the low regularity of the initial data which
is an approximate delta function at~$0.5$.
As~$t$ increases, mass is slowly drawn towards $x=0$ 
because this is where $\alpha$ achieves its minimum value~\cite{angstmann2025global}.
\end{example}

\begin{figure}
\caption{The density (top) and flux (bottom) computed by the FE and 
MC schemes for the problem in \cref{ex: jump alpha 1D}, where
$\alpha(x)$ has a jump discontinuity at~$x=1/2$.}
\label{fig: jump alpha 1D}
\centering
\includegraphics[scale=0.7]{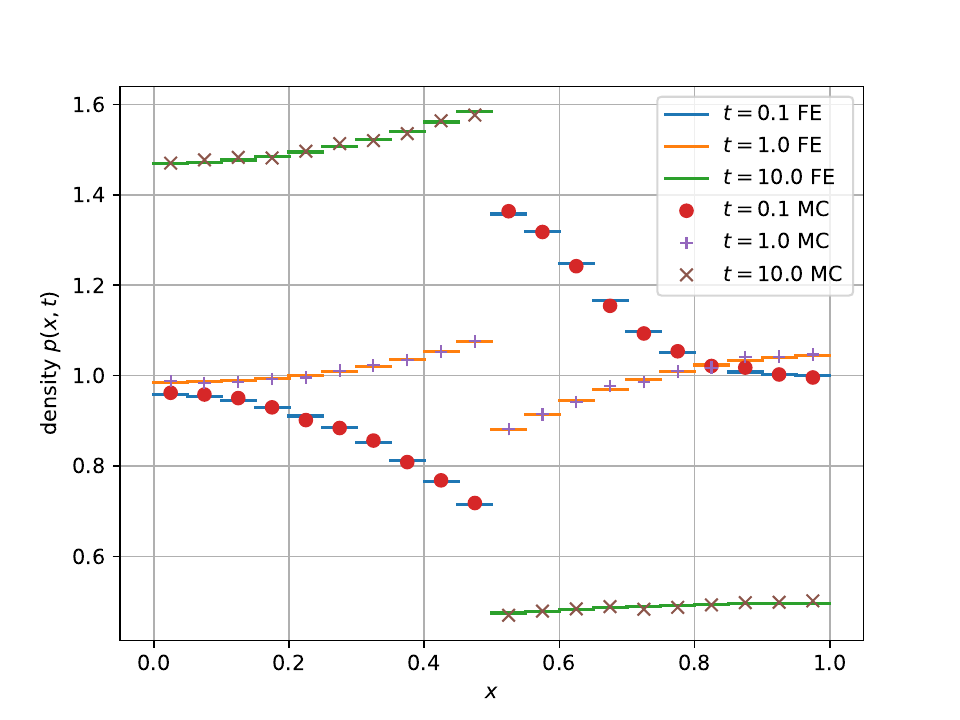}
\includegraphics[scale=0.7]{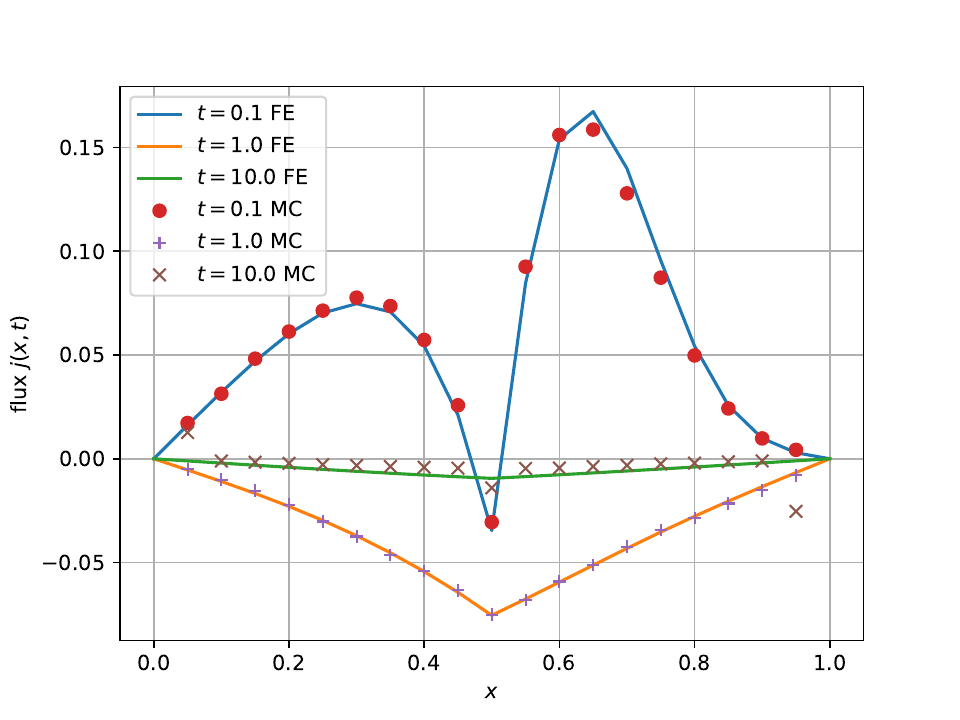}
\end{figure}

\begin{example}\label{ex: jump alpha 1D}
Next, consider a problem in which $\alpha(x)$ is piecewise constant:
\[
\Omega=(0,1),\quad\kappa_{\scalarflux}(x)\equiv1,\quad 
\kappap(x)\equiv0.1,\quad p_0(x)\equiv1,\quad \alpha(x)=\begin{cases}
    0.6&\text{for $0<x<1/2$,}\\
    1.0&\text{for $1/2<x<1$.}
\end{cases}
\]
\cref{fig: jump alpha 1D} shows the density and flux computed by the FE
and MC methods with~$N=20$ elements/cells. Since $N$ is even, the
mesh is aligned with the interface at~$x=0.5$ between the left half of the 
interval~$\Omega$, where the particles experience subdiffusion, and the right half 
where they experience classical diffusion.  The flux is at first mainly positive, 
before becoming negative, with the result that the mass initially moves right but 
then reverses to move left.  Since the flux must be 
square integrable with respect to~$x$, the discontinuity in~$p$ at~$x=0.5$ must 
be such that  $\kappap(x)\partial_t^{1-\alpha(x)}p(x,t)$ is continuous.  Notice
that $p_0$ would be an equilibrium solution if $\alpha$, $\kappap$ and
$\kappa_{\scalarflux}$ were constant.
\end{example}

\begin{figure}
\caption{The density (top) computed by the FE and MC 
schemes for the problem in \cref{ex: dimple alpha 1D}, and the fractional 
exponent~$\alpha(x)$ (bottom).}
\label{fig: dimple alpha 1D}
\centering
\includegraphics[scale=0.7]{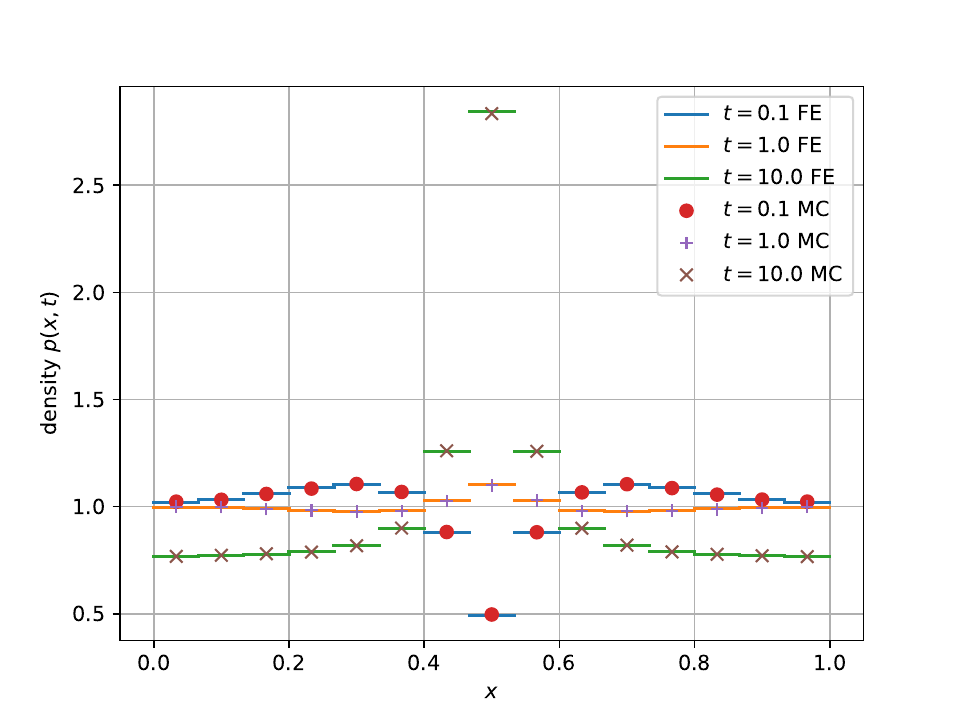}
\includegraphics[scale=0.7]{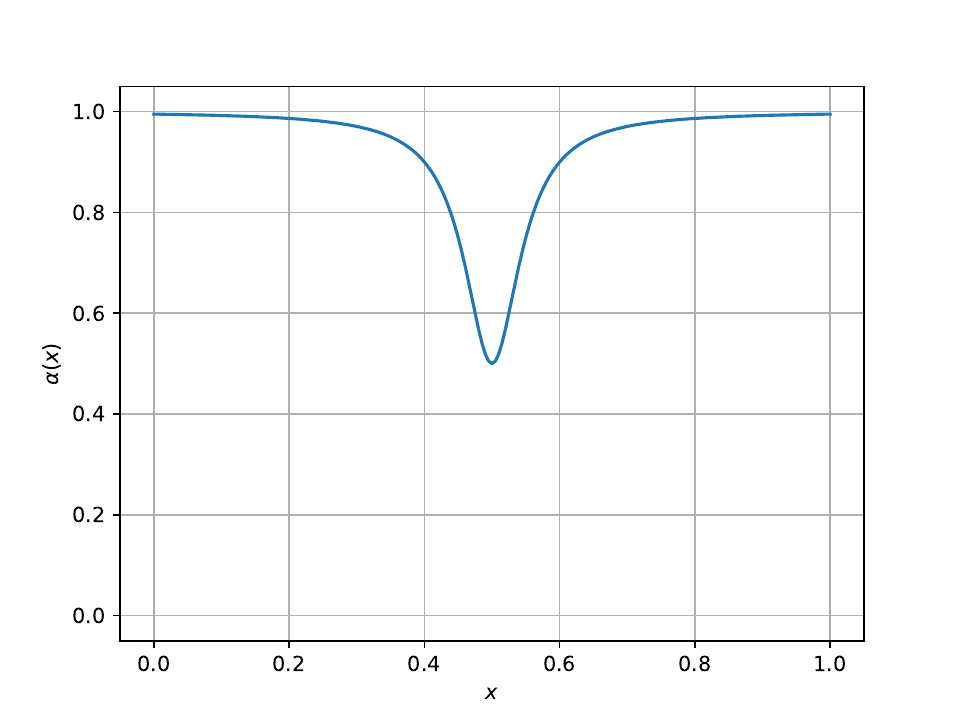}
\end{figure}

\begin{example}\label{ex: dimple alpha 1D}
We repeat the choices in \cref{ex: jump alpha 1D} except that $N=15$ and
\begin{equation}\label{eq: dimple}
\alpha(x)=F(x-0.5; 0.5, 0.05)\quad\text{where}\quad
F(y; m, w)=\frac{m+(y/w)^2}{1+(y/w)^2}.
\end{equation}
The density plot in \cref{fig: dimple alpha 1D} again shows the mass initially moves
away from the most subdiffusive region but then reverses to aggregate around the
point ($x=0.5$) where $\alpha$ achieves its minimum value ($m=0.5$).
\end{example}

\begin{figure}
\caption{The density computed by the FE and MC 
schemes for the problem in \cref{ex: jump kappap 1D}, where $\kappap(x)$ has a jump
discontinuity at~$x=1/2$.} 
\label{fig: jump kappap 1D}
\centering
\includegraphics[scale=0.7]{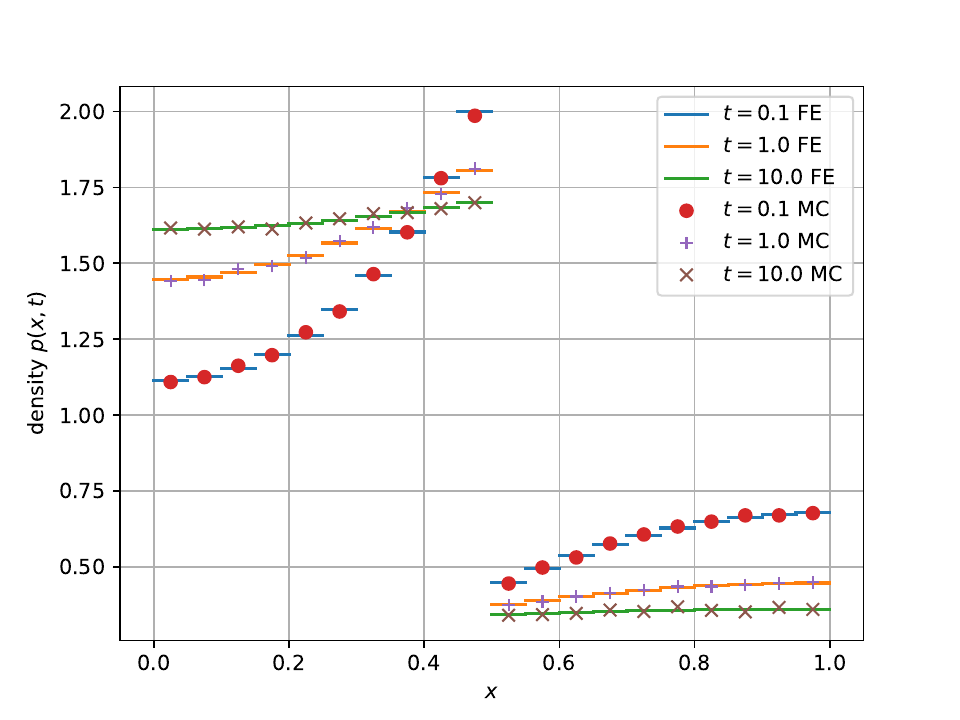}
\end{figure}

\begin{example}\label{ex: jump kappap 1D}
This time, $\alpha$ and $\kappa_{\scalarflux}$ are constant, but $\kappap$ is piecewise constant:
\[
\Omega=(0,1),\quad\kappa_{\scalarflux}(x)\equiv1,\quad\alpha(x)\equiv0.6,\quad
p_0(x)\equiv1,\quad\kappap(x)=\begin{cases}
    0.1&\text{for $0<x<1/2$,}\\
    0.5&\text{for $1/2<x<1$.}
\end{cases}
\]
In \cref{fig: jump kappap 1D}, we see that the density~$p(x,t)$ is again discontinuous 
at~$x=1/2$.  However, unlike in~\cref{fig: jump alpha 1D}, the flux is always 
negative (not  shown).
\end{example}

\begin{figure}
\caption{The density computed by the FE and MC 
schemes for the problem in \cref{ex: jump kappaj 1D}, where $\kappa_{\scalarflux}(x)$
has a jump discontinuity at~$x=1/2$.} 
\label{fig: jump kappaj 1D}
\centering
\includegraphics[scale=0.7]{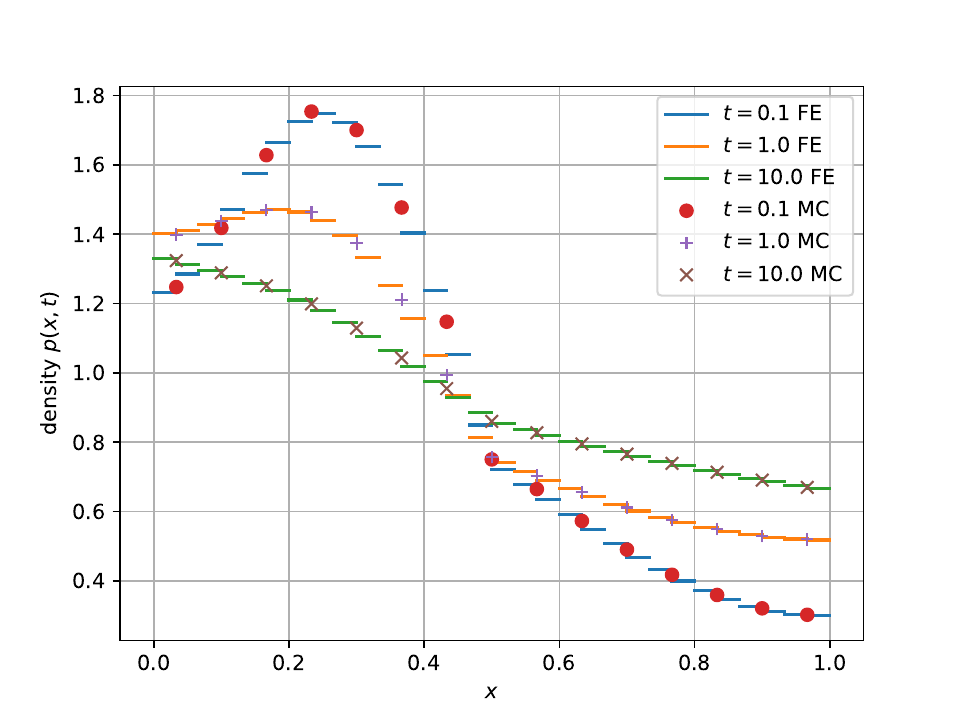}
\end{figure}

\begin{example}\label{ex: jump kappaj 1D}
For our final 1D example, $\alpha$ and $\kappap$ are constant, but $\kappa_{\scalarflux}$ is
piecewise constant:
\[
\Omega=(0,1),\quad\alpha(x)\equiv0.7,\quad\kappap(x)\equiv0.1,\quad
p_0(x)=\frac{2}{1+20(x-\tfrac14)^2},\quad
\kappa_{\scalarflux}=\begin{cases}
    5&\text{for $0<x<1/2$,}\\
    1&\text{for $1/2<x<1$.}
\end{cases}
\]
The lattice has $N=15$ cells, but we use twice as many finite elements so that 
the discontinuity in~$\kappa_{\scalarflux}$
at $x=1/2$ is both a lattice point and a finite element facet.  In this way, 
$\kappa_{\scalarflux}$ has a unique value at each cell facet~$F_{\bs{a}}$, and at the same 
time a continuous restriction to each finite element. Since 
$\kappa_{\scalarflux}(x)\ge1$ for all~$x$, we can again choose $\tau=h_1^2$ so $\theta_1=1$,
with the result that $Q_1(x)=1/5$ for~$0<x<1/2$, and $Q_1(x)=1$ for $1/2<x<1$.  The choice
of~$p_0$ means that the mass is initially concentrated around~$x=1/4$. We see
in \cref{fig: jump kappaj 1D} that the jump in~$\kappa_{\scalarflux}(x)$ at~$x=1/2$ 
manifests as a kink in the graph of~$p$.
\end{example}

\begin{figure}
\caption{The FE (left column) and MC (right column) approximations
to $p(x,t)$ in \cref{ex: alpha dimple 2D} at the times $t=0$ (top row), $t=0.1$ (middle
row) and $t=1.0$ (bottom row).}
\label{fig: dimple alpha 2D early}
\centering\vspace{1em}
\includegraphics[scale=0.5]{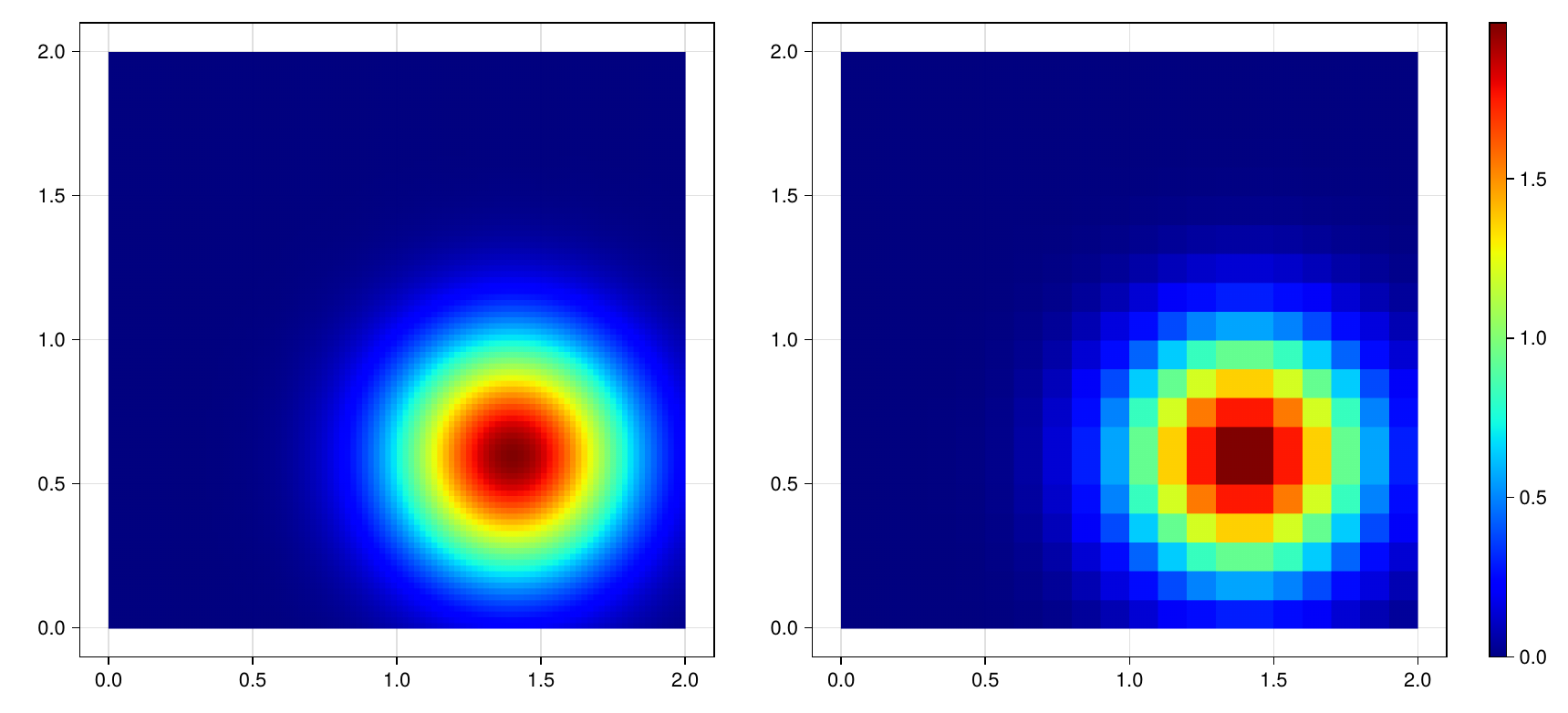}
\includegraphics[scale=0.5]{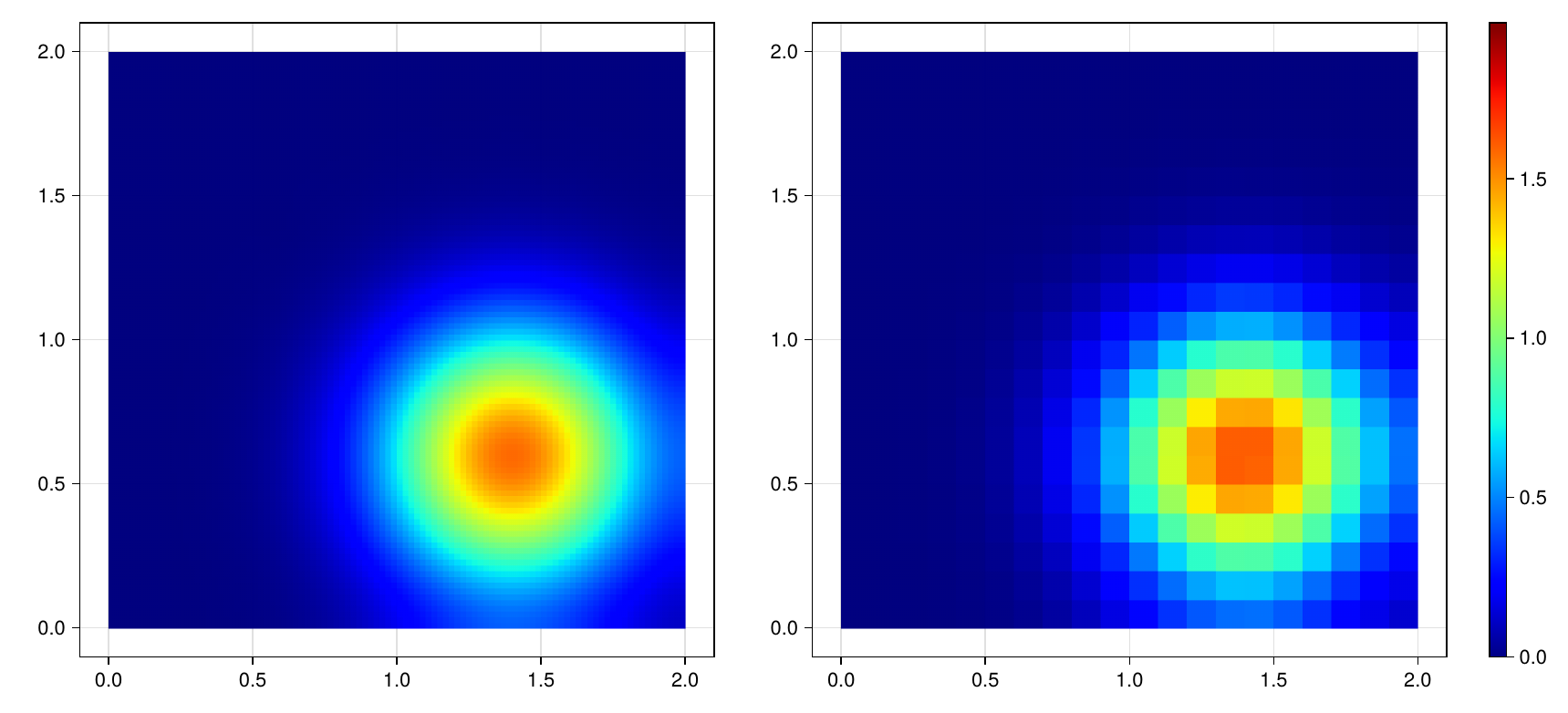}
\includegraphics[scale=0.5]{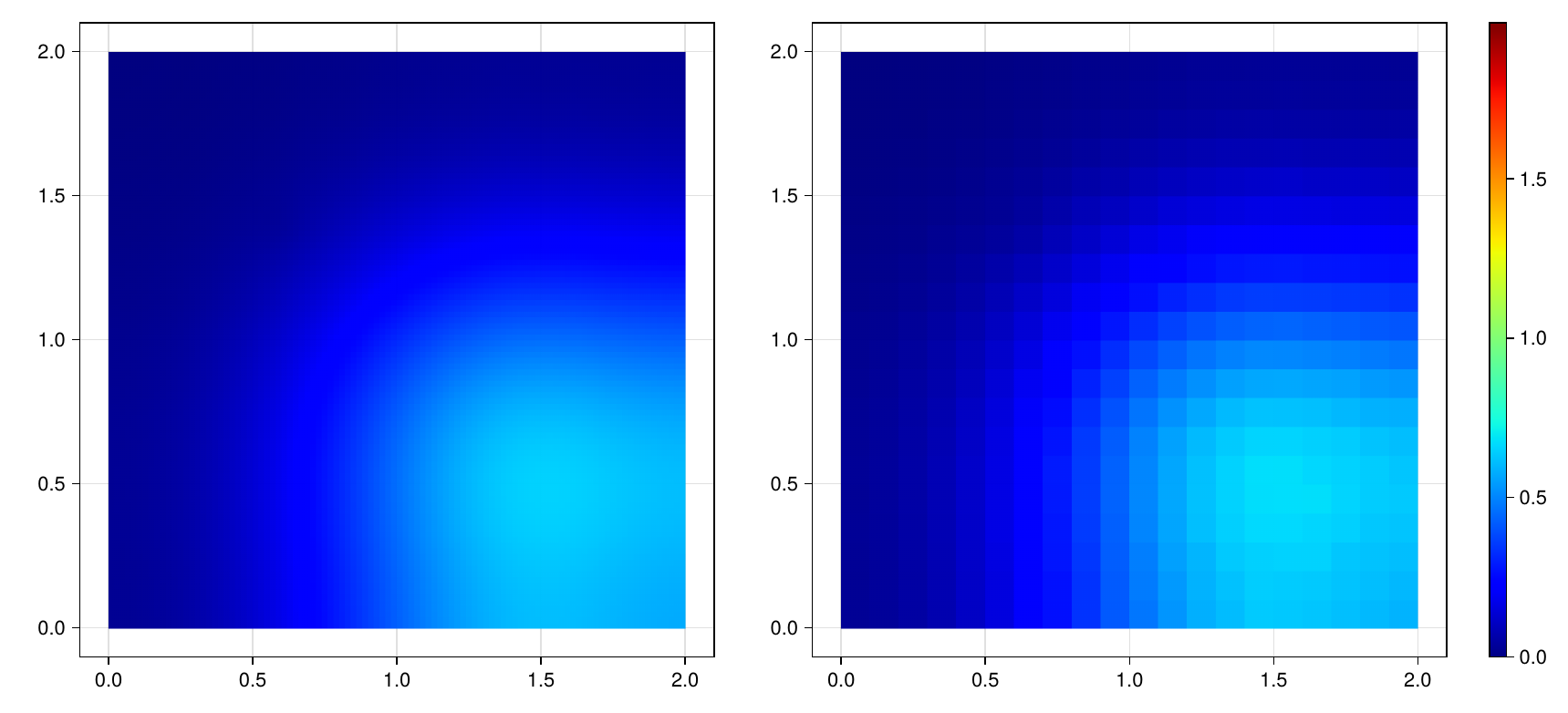}
\end{figure}

\begin{figure}
\caption{Continuation of \cref{fig: dimple alpha 2D early} at times $t=10$ (top row)
and $t=100$ (bottom row).}
\label{fig: dimple alpha 2D late}
\centering\vspace{1em}
\includegraphics[scale=0.5]{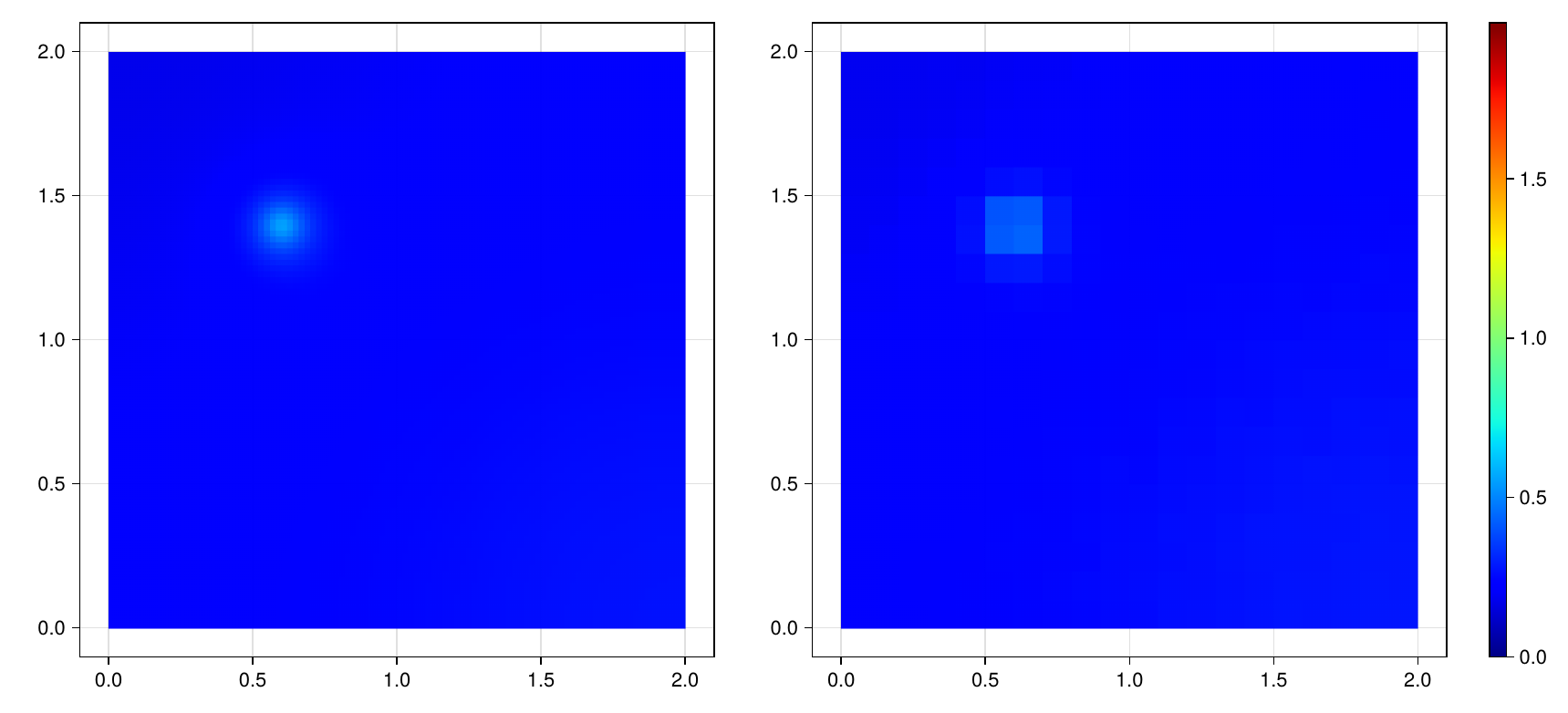}
\includegraphics[scale=0.5]{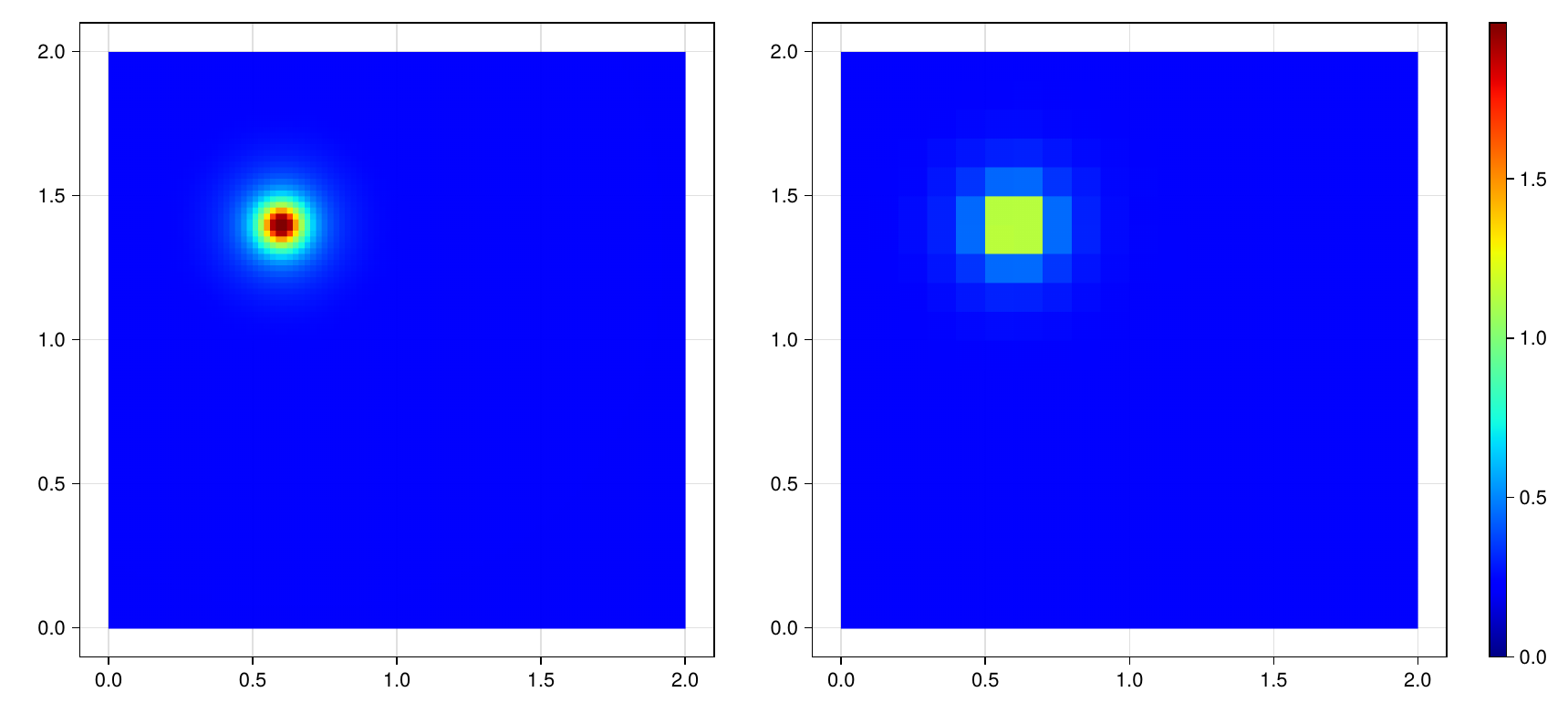}
\end{figure}

\subsection{2D Examples}
We used the Ferrite~\cite{Ferrite} finite element library to implement a 2D solver,
assuming zero-flux boundary conditions $\flux\cdot\bs{n}=0$ on~$\partial\Omega$.  In
all cases we take~$r=0$ in \eqref{eq: space Wh}~and \eqref{eq: space Vh}.  Thus,
$W_h$ is the space of piecewise-constants and $\bs{V}_h$ is the lowest-order 
Raviart--Thomas space. Instead of solving the Schur complement 
equation~\eqref{eq: J hat equation} for~$\Jhatfree$ and
then using \eqref{eq: Phat P0} to obtain~$\widehat{\bs{P}}$, the Ferrite 
implementation effectively solves the block system
\[
\begin{bmatrix}
\Mfree&\bs{0}&-z\Bhat(z)\\
\bs{0}&\bs{I}&\bs{0}\\
\Cfree&\bs{0}&z\bs{D}\end{bmatrix}
\begin{bmatrix}\Jhatfree(z)\\ \Jhatfix\\ \widehat{\bs{P}} \end{bmatrix}
=\begin{bmatrix}\bs{0}\\ \bs{0}\\ \bs{D}\bs{P}_0\end{bmatrix}.
\]

\begin{table}
\caption{Results for \cref{ex: simple 2D}. ($\text{DoF}=\text{Degrees of Freedom}$).}
\label{tab: simple 2D}
\centering
\texttt{
\begin{tabular}{rrr|cc|cc|r}
&&&\multicolumn{2}{c|}{$\epsilon_5$}&
\multicolumn{2}{c|}{$\epsilon_6$}&\\ \hline
$N_1$&$N_2$&\multicolumn{1}{c|}{\textrm{DoF}}&
\textrm{error}&\textrm{rate}&
\textrm{error}&\textrm{rate}&\textrm{seconds}\\
\hline
   20&    20&     1240&   4.51e-04&       &   4.02e-05&       &   0.79\\
   40&    40&     4880&   1.13e-04&  1.992&   1.01e-05&  1.991&   0.14\\
   80&    80&    19360&   2.84e-05&  1.998&   2.53e-06&  1.998&   0.66\\
  160&   160&    77120&   7.10e-06&  1.999&   6.33e-07&  1.999&   3.84\\
  320&   320&   307840&   1.78e-06&  2.000&   1.58e-07&  2.000&  75.28
\end{tabular}
}
\end{table}

\begin{example}\label{ex: simple 2D}
Consider a 2D version of \cref{ex: simple 1D},
\[
\Omega=(0,\pi)^2,\quad \kappaj(\bs{x})=\bs{I},\quad
\kappap(\bs{x})\equiv1,\quad
p_0(\bs{x})=1+\cos x_1\,\cos x_2,
\]
with a constant~$\alpha=0.5$.  The exact solution is 
\[
p(\bs{x},t)=1+E_{\alpha}(-2t^\alpha)\cos x_1\,\cos x_2
\quad\text{and}\quad
\flux(\bs{x},t)=t^{\alpha-1}E_{\alpha,\alpha}(-2t^\alpha)
    \begin{bmatrix}\sin x_1\cos x_2\\ \cos x_1\sin x_2
    \end{bmatrix}.
\]
We define an $N_1\times N_2$ rectangular mesh~$\mathcal{T}_h$ 
on~$\Omega$, and let $\mathcal{C}_h$~and $\mathcal{V}_h$ denote
the sets of element centroids and vertices, respectively.
Let~$\Pi_h$ denote the orthoprojector from~$L^2(\Omega)$ onto
the subspace of continuous piecewise bilinear functions, and
let it act componentwise to construct a continuous vector 
field~$\Pi_h\,\flux_{h,\NQ}$. In \cref{tab: simple 2D}, the
errors
\begin{equation}
\begin{aligned}
\epsilon_5&=\epsilon_5(N_1,N_2,t)=\max_{\bs{x}\in\mathcal{C}_h}
\bigl|p_{h,\NQ}(\bs{x}, t)-p(\bs{x},t)\bigr|,\\
\epsilon_6&=\epsilon_6(N_1,N_2,t)=\max_{\bs{x}\in\mathcal{V}_h}
\bigl|\Pi_h\,\flux_{h,\NQ}(\bs{x}, t)-\flux(\bs{x}, t)\bigr|,
\end{aligned}    
\end{equation}
are both $O(h^2)$ when~$t=1$.  Even with over $300,000$ degrees
of freedom the computation takes only about $75$~seconds.
\end{example}

\begin{example}\label{ex: alpha dimple 2D}
Let 
\[
\Omega=(0,2)^2,\quad\kappa_{\flux}(\bs{x})\equiv\bs{I},\quad
\kappap(\bs{x})\equiv0.2,\quad
\alpha(\bs{x})=F(|\bs{x}-(0.6,1.4)|; 0.5, 0.1),\quad
\]
where $F$ is as in~\eqref{eq: dimple}, and define the initial data 
\[
p_0(\bs{x})=G\bigl(x_1-1.4, x_2-0.6; 0.4\bigr)\quad\text{where}\quad
G(y_1, y_2; w)=\frac{\exp\bigl(-(y_1^2+y_2^2)/w^2\bigr)}{\pi w^2}.
\]
Thus, $\alpha$ attains its unique global minimum value of~$0.5$ at the point~$(0.6,1.4)$, whereas $p_0$ is a Gaussian centred at~$(1.4,0.6)$.  Note that $G$ is normalised so that 
$\iint_{\mathbb{R}^2}G(\bs{y};w)\,\ud y_1\,\ud y_2=1$ for all~$w>0$.  We computed the
finite element solution~$p_{h,\NQ}(\bs{x},t)$ using a $100\times100$ rectangular mesh
and $\NQ=10$ in the quadrature approximation~\eqref{eq: P NQ} to the Laplace inversion
formula. We also computed the Monte Carlo solution on a $20\times20$ lattice using
$10^6$~random walkers.  \cref{fig: dimple alpha 2D early} shows the early evolution
of both solutions: as expected, the particles diffuse away from the initial peak 
at~$(1.4,0.6)$.  \cref{fig: dimple alpha 2D late} shows the later evolution of the
solution, with the mass slowly aggregating around the global minimum point of~$\alpha$.
\end{example}

\begin{figure}
\caption{The FE density for the problem of \cref{ex: ellipse} at $t=0$ (left) and
$t=100$ (right).}
\label{fig: ellipse}
\centering
\includegraphics[scale=0.25]{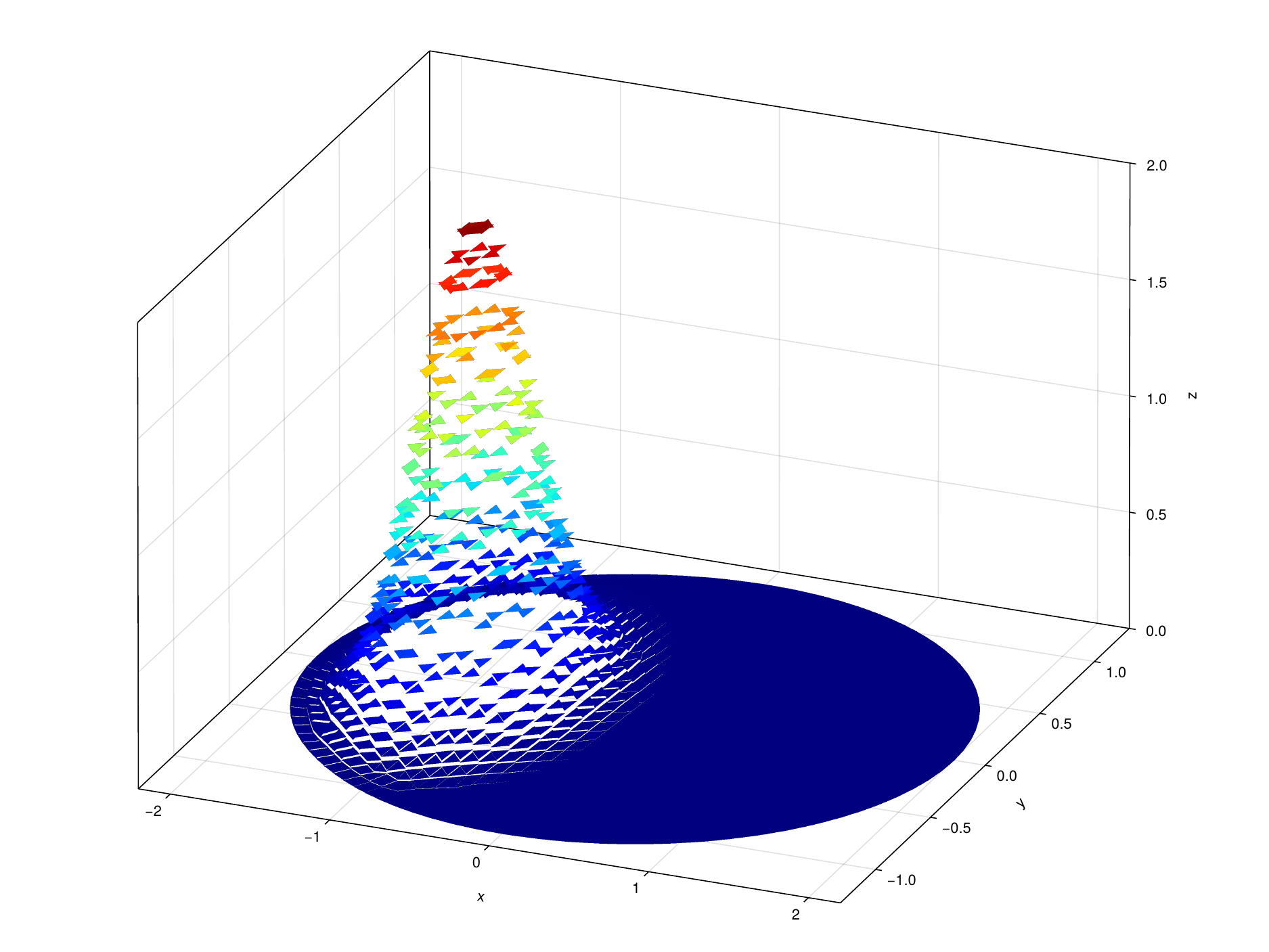}
\includegraphics[scale=0.25]{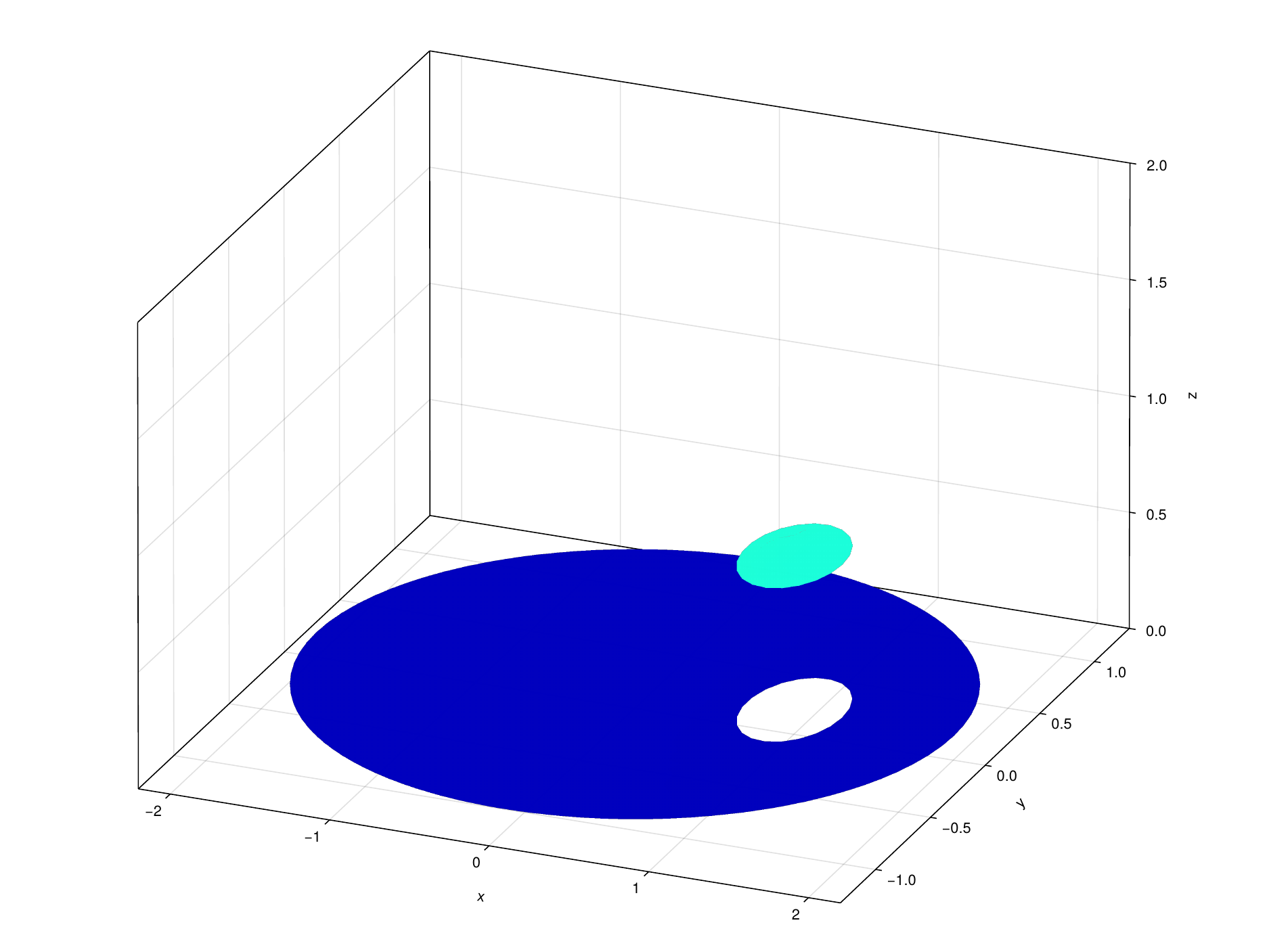}
\end{figure}

\begin{example}\label{ex: ellipse}
In our final example, $\Omega$ is the ellipse with major axis $(-2,2)\times\{0\}$ and
minor axis~$\{0\}\times(-1,1)$.  For $G$ as in \cref{ex: alpha dimple 2D} and with~$D$ 
denoting the disk having centre~$(1,0)$ and radius~$0.3$, we let
\[
p_0(\bs{x})=G(x_1+1,x_2;0.4),\quad
\kappaj(\bs{x})\equiv\bs{I},\quad\kappap(\bs{x})\equiv0.25,\quad
\alpha(\bs{x})=\begin{cases}
    1.0&\text{for $\bs{x}\in\Omega\setminus D$,}\\
    0.6&\text{for $\bs{x}\in D$.}
\end{cases}
\]
Thus, the particles experience subdiffusion in the disk~$D$ but classical diffusion
everywhere else. \cref{fig: ellipse} shows surface plots of the FE 
density~$p_{h,\NQ}(\bs{x},t)$ at~$t=0$ and at~$t=100$, computed using a triangulation 
with $1,992$~elements. As expected, mass aggregates slowly in~$D$.
\end{example}
\bibliographystyle{plainurl}
\bibliography{mainbib}

@article{angstmann2025global,
title={The Global Diffusion Limit for the Space Dependent Variable-Order Time-Fractional Diffusion Equation},
author={Angstmann, Christopher N. and Han, Daniel S. and Henry, Bruce I. and Huang, Boris Z. and 
Xu, Zhuang},
journal = {Proc. R. Soc. A},
volume = {482},
year = {2026}, 
number = {2345},
pages = {20260184},
doi = {10.1098/rspa.2026.0184},
}

@book{BinghamEtAl1989,
author={N. H. Bingham and C. M. Goldie and J. L. Teugels}, 
title = {Regular Variation, 2nd ed.}, 
publisher = {Cambridge University Press}, 
year = {1989}, 
doi= {10.1017/CBO9780511721434},
}

@book{BoffiEtAl2013,
author={Daniele Boffi and Franco Brezzi and Michael Fortin},
title={Mixed Finite Element Methods and Applications},
publisher={Springer},
year={2013},
doi={10.1007/978-3-642-36519-5},
}

@article{briggs2013simultaneous,
title={Simultaneous estimation of local-scale and flow path-scale dual-domain mass transfer parameters using geoelectrical monitoring},
author={Briggs, Martin A. and Day-Lewis, Frederick D. and Ong, John B. T. and Curtis, Gary P. and 
Lane, John W.},
journal={Water Resources Research},
volume={49},
number={9},
pages={5615--5630},
year={2013},
publisher={Wiley Online Library},
doi = {10.1002/wrcr.20397},
}

@misc{Ferrite,
author = {Kristoffer Carlsson and Fredrik Ekre and Ferrite.jl contributors},
doi = {10.5281/zenodo.13862652},
title = {Ferrite.jl},
journal = {GitHub repository},
howpublished = {\url{https://github.com/Ferrite-FEM/Ferrite.jl}},
}

@article{chechkin2005fractional,
title={Fractional diffusion in inhomogeneous media},
author={Chechkin, Aleksei V and Gorenflo, R and Sokolov, Igor M},
journal={Journal of Physics A: Mathematical and General},
volume={38},
number={42},
pages={L679},
year={2005},
publisher={IOP Publishing},
doi = {10.1088/0305-4470/38/42/L03},
}

@article{drazer1999experimental,
title={Experimental evidence of power-law trapping-time distributions in porous media},
author={Drazer, German and Zanette, Dami{\'a}n H.},
journal={Physical Review E},
volume={60},
number={5},
pages={5858},
year={1999},
publisher={APS},
doi = {10.1103/PhysRevE.60.5858},
}

@article{fedotov2019asymptotic,
title={Asymptotic behavior of the solution of the space dependent variable order fractional diffusion equation: Ultraslow anomalous aggregation},
author={Fedotov, Sergei and Han, Daniel},
journal={Physical Review Letters},
volume={123},
number={5},
pages={050602},
year={2019},
publisher={APS},
doi = {10.1103/PhysRevLett.123.050602},
}

@article{fedotov2021variable,
author = {Fedotov, Sergei and Han, Daniel and Zubarev, Andrey Yu and Johnston, Mark and Allan, Victoria J.},
title = {Variable-order fractional master equation and clustering of particles: non-uniform lysosome distribution},
journal = {Philosophical Transactions of the Royal Society A: Mathematical, Physical and Engineering Sciences},
volume = {379},
number = {2205},
pages = {20200317},
year = {2021},
month = {07},
issn = {1364-503X},
doi = {10.1098/rsta.2020.0317},
}

@article{fulger2008monte,
title={Monte {C}arlo simulation of uncoupled continuous-time random walks yielding a stochastic solution of the space-time fractional diffusion equation},
author={Fulger, Daniel and Scalas, Enrico and Germano, Guido},
journal={Physical Review E},
volume={77},
number={2},
pages={021122},
year={2008},
publisher={APS},
doi={10.1103/PhysRevE.77.021122}
}

@article{nie2026analysis,
  title={Analysis and numerical approximation for space-dependent variable-order fractional diffusion equation in the flowing media},
  author={Nie, Daxin and Sun, Jing and Deng, Weihua},
  journal={IMA Journal of Numerical Analysis},
  volume={46},
  number={5},
  pages={2335--2371},
  year={2026},
  publisher={Oxford University Press},
  doi={10.1093/imanum/draf070}
}

@book{Podlubny1999,
author = {I. Podlubny},
title = {Fractional Differential Equations},
publisher = {Academic Press},
year = {1999},
doi={10.1016/S0076-5392(99)X8001-5}
}

@article{xu2011subdiffusion,
  title={Subdiffusion of a sticky particle on a surface},
  author={Xu, Q. and Feng, L. and Sha, R. and Seeman, N. C. and Chaikin, P. M.},
  journal={Physical Review Letters},
  volume={106},
  number={22},
  pages={228102},
  year={2011},
  publisher={APS},
  doi={10.1103/PhysRevLett.106.228102},
}

@article{wong2004anomalous,
  title={Anomalous diffusion probes microstructure dynamics of entangled F-actin networks},
  author={Wong, Ian Y. and Gardel, Margaret L. and Reichman, David R. and Weeks, Eric R. and 
  Valentine, Megan T. and Bausch, Andreas R. and Weitz, David A.},
  journal={Physical review letters},
  volume={92},
  number={17},
  pages={178101},
  year={2004},
  publisher={APS},
  doi={10.1103/PhysRevLett.92.178101}
}

@article{scher1975anomalous,
  title={Anomalous transit-time dispersion in amorphous solids},
  author={Scher, Harvey and Montroll, Elliott W.},
  journal={Physical Review B},
  volume={12},
  number={6},
  pages={2455},
  year={1975},
  publisher={APS},
  doi={10.1103/PhysRevB.12.2455}
}

@article{schumm1989spatially,
  title={Spatially resolved and energy-resolved defect kinetics in a-Si: H: A comprehensive study by phase-shift analysis of modulated photocurrents},
  author={Schumm, G. and Bauer, G. H.},
  journal={Physical Review B},
  volume={39},
  number={8},
  pages={5311},
  year={1989},
  publisher={APS},
  doi={10.1103/PhysRevB.39.5311}
}

@article{terenzi2019spatially,
  title={Spatially-resolved 1H NMR relaxation-exchange measurements in heterogeneous media},
  author={Terenzi, Camilla and Sederman, Andrew J. and Mantle, Michael D. and Gladden, Lynn F.},
  journal={Journal of Magnetic Resonance},
  volume={299},
  pages={101--108},
  year={2019},
  publisher={Elsevier},
  doi={10.1016/j.jmr.2018.12.010}
}

@article{roth2020inhomogeneous,
  title={Inhomogeneous parametric scaling and variable-order fractional diffusion equations},
  author={Roth, Philipp and Sokolov, Igor M.},
  journal={Physical Review E},
  volume={102},
  number={1},
  pages={012133},
  year={2020},
  publisher={APS},
  doi={10.1103/PhysRevE.102.012133}
}

@book{Gatica2014,
author = {Gabriel N. Gatica},
title = {A Simple Introduction to the Mixed Finite Element Method},
publisher = {Springer},
year = {2014},
doi={10.1007/978-3-319-03695-3}
}

@article{kozubowski1999univariate,
  title={Univariate geometric stable laws},
  author={Kozubowski, Tomasz J. and Rachev, Svetlozar T.},
  journal={Journal of Computational Analysis and Applications},
  volume={1},
  number={2},
  pages={177--219},
  year={1999},
  publisher={Springer},
  doi={10.1023/A:1022629726024}
}

@article{hulianytskyi2020weak,
  title={Weak solvability of the variable-order subdiffusion equation},
  author={Hulianytskyi, Andrii},
  journal={Fractional Calculus and Applied Analysis},
  volume={23},
  number={3},
  pages={920--934},
  year={2020},
  publisher={De Gruyter},
  doi={10.1515/fca-2020-0047}
}

@article{straka2018variable,
  title={Variable order fractional {F}okker--{P}lanck equations derived from continuous time random walks},
  author={Straka, Peter},
  journal={Physica A: Statistical Mechanics and its Applications},
  volume={503},
  pages={451--463},
  year={2018},
  publisher={Elsevier},
  doi={10.1016/j.physa.2018.03.010}
}

@misc{McLean2026,
author = {William McLean},
title = {Heterogeneous{S}ubdiffusion.jl},
year = {2026},
publisher = {Github},
howpublished = {https://github.com/billmclean/\allowbreak HeterogeneousSubdiffusion.jl.git},
url = {https://github.com/billmclean/HeterogeneousSubdiffusion.jl.git},
}

@article{JohnsonThomee1981,
author = {Claes Johnson and Vidar Thom\'ee},
title = {Error estimates for some mixed finite element methods for parabolic type problems},
journal = {RAIRO. Analyse numérique},
volume = {15},
year = {1981},
number = {1},
pages= {41--78},
url = {https://www.numdam.org/item/M2AN_1981__15_1_41_0/},
doi={10.1051/m2an/1981150100411}
}

@inProceedings{LeGiaMcLean2011,
author = {Quoc Thong Le Gia and William McLean},
title = {Numerical solution of a parabolic equation on the sphere using {L}aplace transforms 
and radial basis functions},
series = {ANZIAM J.},
volume = {52},
pages = {C89--C102},
year = {2011},
booktitle = {Proceedings of the 15th Biennial Computational Techniques and Applications 
Conference, CTAC-2010},
editor = {W. McLean  and A. J. Roberts},
month = {May},
url = {http://anziamj.austms.org.au/ojs/index.php/ANZIAMJ/article/view/3922 [May 6, 2011]},
doi={10.21914/anziamj.v52i0.3922}
}

@article{McLeanThomee2010,
author = {William Mclean and Vidar Thom\'ee},
title = {Maximum-norm error analysis of a numerical solution via {L}aplace
transformation and quadrature of a fractional-order evolution equation},
journal = {IMA J. Numer. Anal.},
volume = {30},
pages = {208--230},
year = {2010},
doi={10.1093/imanum/drp004}
}

@article{WeidemanTrefethen2007,
author = {J. A. C. Weideman and L. N. Trefethen},
title = {Parabolic and hyperbolic contours for computing the {B}romwich integral},
journal = {Math. Comp.},
volume = {76},
number = {259},
pages = {1341--1356},
year = {2007},
doi={10.1090/S0025-5718-07-01945-X}
}

@article{LopezFernandezPalencia2004,
author = {M. L\'opez-Fern\'andez and C. Palencia},
title = {On the numerical inversion of the {L}aplace transform
of certain holomorphic mappings},
journal = {Appl. Numer. Math.},
volume = {51},
pages = {289--303},
year = {2004},
doi={10.1016/j.apnum.2004.06.015}
}

@book{Thomee2006,
author = {Vidar Thom\'ee},
title = {Galerkin Finite Element Methods for Parabolic Problems, 2nd Edition},
year = {2006},
publisher = {Springer},
doi={10.1007/3-540-33122-0}
}

\end{document}